\documentclass[11pt,reqno, a4paper]{amsart}
\usepackage[margin=20mm]{geometry}
\usepackage{amsmath,amssymb,amsthm}
\usepackage{lmodern}
\usepackage{hyperref}

\AtBeginDocument{%
  \setlength{\abovedisplayskip}{10pt plus 2pt minus 2pt}%
  \setlength{\belowdisplayskip}{10pt plus 2pt minus 2pt}%
  \setlength{\abovedisplayshortskip}{6pt plus 2pt minus 2pt}%
  \setlength{\belowdisplayshortskip}{6pt plus 2pt minus 2pt}%
}
\allowdisplaybreaks
\numberwithin{equation}{section}

\newtheorem{theorem}{Theorem}[section]
\newtheorem{corollary}[theorem]{Corollary}
\newtheorem{lemma}[theorem]{Lemma}
\newtheorem{proposition}[theorem]{Proposition}

\newcommand{\D}{\mathbb{D}}
\newcommand{\T}{\mathbb{T}}
\newcommand{\R}{\mathbb{R}}
\newcommand{\C}{\mathbb{C}}
\newcommand{\Z}{\mathbb{Z}}
\newcommand{\E}{\mathbb{E}}
\newcommand{\Prob}{\mathbb{P}}
\newcommand{\B}{\mathcal{B}}
\newcommand{\BMOA}{\mathrm{BMOA}}
\newcommand{\BMO}{\mathrm{BMO}}
\newcommand{\one}{\mathbf{1}}
\newcommand{\sgn}{\operatorname{sgn}}
\newcommand{\dist}{\operatorname{dist}}
\newcommand{\RePart}{\operatorname{Re}}
\newcommand{\ImPart}{\operatorname{Im}}
\newcommand{\Log}{\operatorname{Log}}
\newcommand{\Mop}{\mathcal{M}}

\title[   Carleson Measures for the Bloch Space and \texorpdfstring{$\BMOA$}{BMOA}]{ Carleson Measures for the Bloch Space and \texorpdfstring{$\BMOA$}{BMOA}}

\author{Wujun Cao, Songxiao Li  and Mengmeng Zhou }
	
 \address{Wujun Cao: Department of Mathematics, Shantou University, 515063, Shantou, Guangdong, P.R. China.}
\email{24wjcao@stu.edu.cn}

\address{Songxiao Li\\   Department of Mathematics, Shantou University, Shantou 515063, Guangdong, P.R. China.  }
\email{jyulsx@163.com}

 \thanks{Corresponding author: Songxiao Li.}

\address{Mengmeng Zhou\\   Department of Mathematics, Shantou University, Shantou 515063, Guangdong, P.R. China.  }
\email{25mmzhou@stu.edu.cn}

\subjclass[2020]{Primary 30H30, 30H35; Secondary 30H25, 46E30}
\keywords{Bloch space, $\BMOA$, $p$-Carleson measure, narrow Carleson box, Bergman projection, compact embedding}

\begin{document}

\begin{abstract}
Let $0 < p < \infty$ and let $\mu$ be a finite positive Borel measure on the unit disc $\D$. We characterize $p$-Carleson measures for the Bloch space $\B$ and for $\BMOA$. For $\B$, boundedness and compactness of $J_\mu : \B \to L^p(\mu)$ are equivalent and are given by narrow Carleson box integrals and by a single Bloch function $F_\mu = P(\sgn P\mu)$ simultaneously.  For $\BMOA$, boundedness and compactness of $J_\mu : \BMOA \to L^p(\mu)$ are equivalent and are given by a single Carleson box integral, a local vanishing box integral, factorization by a Carleson measure, and a boundary logarithmic integral.
\end{abstract}

\maketitle

\section{Introduction}

Let $\D = \{z \in \C : |z| < 1\}$ be the open unit disc, let $\T = \{z \in \C : |z| = 1\}$ be the unit circle, and let $H(\D)$ denote the space of all analytic functions on $\D$. Throughout this paper, $0 < p < \infty$ and $\mu$ is a positive Borel measure on $\D$. We write $J_\mu f = f$ for the inclusion operator from a space $X \subset H(\D)$ into $L^p(\mu)$. A positive Borel measure $\mu$ on $\D$ is called a $p$-Carleson measure for $X$ if the inclusion operator $J_\mu : X \to L^p(\mu)$ is bounded. Whenever $X$ contains the constant function $1$, boundedness of $J_\mu$ gives $\mu(\D) = \|J_\mu(1)\|_{L^p(\mu)}^p < \infty$. Hence we assume throughout that $\mu$ is a finite positive Borel measure on $\D$.

We study two classical spaces of analytic functions on $\D$ with logarithmic growth near the boundary: the Bloch space $\B$ and the space $\BMOA$ of analytic functions of bounded mean oscillation. The Bloch space $\B$ consists of all $f \in H(\D)$ satisfying
\[
\|f\|_{\B} = |f(0)| + \sup_{z \in \D} (1 - |z|^2)|f'(z)| < \infty.
\]
The space $\BMOA$ consists of all functions $f$ in the Hardy space $H^2(\D)$ whose radial boundary function $f^*$ belongs to $\BMO(\T)$, endowed with the norm
\[
\|f\|_{\BMOA}^2 = |f(0)|^2 + \sup_{J \subseteq \T} \frac{1}{|J|} \int_J |f^*(\zeta) - (f^*)_J|^2\,|d\zeta|,
\]
where the supremum is taken over all arcs $J \subseteq \T$, $|J|$ is the normalized arc length of $J$, and $(f^*)_J = |J|^{-1} \int_J f^*(\zeta)\,|d\zeta|$. Equivalently (see \cite{Garnett,XiaoBook}),
\begin{equation}\label{eq:bmoa-carleson}
\|f\|_{\BMOA}
\asymp |f(0)| + \sup_{a \in \D} \|f \circ \phi_a - f(a)\|_{H^2} 
\asymp |f(0)| + \left(\sup_{J \subseteq \T} \frac{1}{|J|} \int_{R(J)} |f'(z)|^2 (1 - |z|)\,dA(z)\right)^{1/2},
\end{equation}
where $\phi_a(z) = (a - z)/(1 - \bar a z)$, $dA$ is normalized area measure on $\D$, and $R(J) = \{r\zeta : 1 - |J| \le r < 1,\ \zeta \in J\}$ is the Carleson box over $J$ (with $R(\T) = \D$). The submean value property applied to $|f'|^2$ in \eqref{eq:bmoa-carleson} gives $(1 - |z|)|f'(z)| \lesssim \|f\|_{\BMOA}$, so $\BMOA \subset \B$ continuously. Recall also that for every $s > 1$, the holomorphic $Q_s$ space defined by $\sup_{J \subseteq \T} |J|^{-s} \int_{R(J)} |f'(z)|^2 (1 - |z|)^s\,dA(z) < \infty$ coincides with $\B$ with equivalent norms (while $Q_1 = \BMOA$), so our results for $\B$ apply equally to $Q_s$ for all $s > 1$.

The study of $p$-Carleson measures for spaces of analytic functions goes back to Carleson's theorem for Hardy spaces. For the Bloch space $\B$, Girela, Pel\'aez, P\'erez-Gonz\'alez, and R\"atty\"a \cite{GPPR} showed that
\begin{equation}\label{eq:gppr}
\begin{aligned}
\int_{\D} \left(\log\frac{1}{1-|z|}\right)^p d\mu(z) < \infty
&\implies J_\mu : \B \to L^p(\mu)\ \text{is bounded} \\
&\implies \int_{\D} \left(\log\frac{1}{1-|z|}\right)^{p/2} d\mu(z) < \infty.
\end{aligned}
\end{equation}
Neither reverse implication holds in general. The first condition is sharp when $\mu$ lies on a single radius, and the second is sharp when $\mu$ is rotation invariant. Later, Bao, Du, Wulan, and Zhu \cite{BDWZ} described Bloch Carleson measures using Green potentials and weighted Bergman spaces. Recently, Hu and Zhou \cite{HZ} described $p$-Carleson measures and vanishing $p$-Carleson measures for $\B$ and $Q_s$ (including $\BMOA = Q_1$) for all $0 < p < \infty$ by dyadic tent capacities and weighted Gram matrices, and Bao, Sun, and Wang \cite{BSW} also characterized $p$-Carleson measures for $\B$ ($0 < p < \infty$) and proved that boundedness and compactness coincide. 

However, several natural questions remain. First, for $\B$, one wants a single explicit analytic test function $F_\mu = P(\sgn P\mu)$ that works simultaneously for all $0 < p < \infty$ (and reduces to $\|P\mu\|_{A^1}$ at $p = 1$), together with continuous, grid-free geometric integral characterizations without dyadic trees, capacities, or unknown weights. Second, for $\BMOA$, one wants a direct integral reading only one Carleson box mass at each point, a local vanishing box test, a factorization through a classical Carleson measure, and a comparison with boundary logarithmic integrals.

The aim of this paper is to answer these questions. To state our results for the Bloch space, for $0 < h < 1$ and $0 \le \theta < 2\pi$ we define the narrow Carleson box
\begin{equation}\label{eq:narrow-box}
S = S(\theta, h) = \left\{w \in \D : 1 - |w| \le h,\ -\frac{\pi h}{16} \le \arg(e^{-i\theta} w) < \frac{\pi h}{16}\right\},
\end{equation}
where $\arg$ denotes the principal argument in $[-\pi, \pi)$ and the origin is assigned argument $0$. Bisecting the base arc while keeping the height $h$ splits $S(\theta, h)$ into its left half $S_-$ (where $-\frac{\pi h}{16} \le \arg(e^{-i\theta} w) < 0$) and its right half $S_+$ (where $0 \le \arg(e^{-i\theta} w) < \frac{\pi h}{16}$). For $z \in S$, let $S_z$ denote the half ($S_-$ or $S_+$) containing $z$. For any complex number $u$, we write $\sgn u = u / |u|$ if $u \ne 0$ and $\sgn 0 = 0$. Define the angular concentration function
\begin{equation}\label{eq:Vmu-def}
V_\mu(z) = \frac{8}{\pi} \left|\iint_{z\in S(\theta, h)  } \sgn\bigl(2\mu(S_z) - \mu(S)\bigr)\,\frac{d\theta\,dh}{h^2}\right|, \qquad z \in \D.
\end{equation}
For fixed $z \in \D \setminus \{0\}$, the set of angles $\theta \in [0, 2\pi)$ such that $z \in S(\theta, h)$ has length $\pi h / 8$ for every $h \in [1 - |z|, 1)$, and is empty when $h < 1 - |z|$, so
\[
0 \le V_\mu(z) \le \frac{8}{\pi} \int_{1-|z|}^{1} \frac{\pi h}{8}\,\frac{dh}{h^2} = \log\frac{1}{1-|z|}.
\]
We also define the Bergman transform of $\mu$ and its associated Bergman-phase function by
\begin{equation}\label{eq:Pmu-Fmu}
P\mu(z) = \int_{\D} \frac{d\mu(w)}{(1 - z\bar w)^2},
\qquad
F_\mu(z) = P(\sgn P\mu)(z) = \int_{\D} \frac{\sgn\bigl(P\mu(w)\bigr)}{(1 - z\bar w)^2}\,dA(w),
\qquad z \in \D.
\end{equation}
Because $\|\sgn P\mu\|_\infty \le 1$ and the Bergman projection $P : L^\infty(\D) \to \B$ is bounded, $F_\mu$ belongs to $\B$ with $\|F_\mu\|_{\B} \le C$ for an absolute constant $C$ independent of $\mu$.

Throughout the paper, $A \lesssim B$ means $A \le C B$ for a positive constant $C$, and $A \asymp B$ means $A \lesssim B$ and $B \lesssim A$. Our first main theorem gives six equivalent characterizations of $p$-Carleson measures for the Bloch space.  

\begin{theorem}\label{thm:bloch}
Let $0 < p < \infty$ and let $\mu$ be a finite positive Borel measure on $\D$. The following  statements are equivalent:
\begin{enumerate}
\item[(i)] The inclusion mapping $J_\mu : \B \to L^p(\mu)$ is bounded.
\item[(ii)] The inclusion mapping $J_\mu : \B \to L^p(\mu)$ is compact.
\item[(iii)] The measure $\mu$ satisfies
\begin{equation}\label{eq:bloch-Vmu}
\int_{\D} \left(\log\frac{1}{1-|z|}\right)^{p/2} d\mu(z) + \int_{\D} V_\mu(z)^p\,d\mu(z) < \infty.
\end{equation}
\item[(iv)] The measure $\mu$ satisfies
\begin{equation}\label{eq:bloch-ratio}
\int_{\D} \left(\log\frac{1}{1-|z|}\right)^{p/2} d\mu(z)
+ \int_{\D} \left(\frac{8}{\pi} \iint_{S(\theta, h) \ni z} \frac{|\mu(S_-) - \mu(S_+)|}{\mu(S)}\,\frac{d\theta\,dh}{h^2}\right)^p d\mu(z) < \infty.
\end{equation}
\item[(v)] The Bergman-phase function $F_\mu = P(\sgn P\mu)$ in \eqref{eq:Pmu-Fmu} satisfies
\begin{equation}\label{eq:bloch-Fmu}
\int_{\D} \left(\log\frac{e}{1-|z|} + |F_\mu(z)|^2\right)^{p/2} d\mu(z) < \infty.
\end{equation}
\item[(vi)] With $\mu_I = \mu|_{R(I)}$, uniformly over all closed arcs $I \subseteq \T$,
\begin{equation}\label{eq:bloch-Fmu-local}
\lim_{|I| \to 0} \int_{R(I)} \left(\log\frac{e}{1-|z|} + |F_{\mu_I}(z)|^2\right)^{p/2} d\mu(z) = 0.
\end{equation}
\end{enumerate}
\end{theorem}

We now turn to $\BMOA$. Identify $\T$ with $\R/\Z$ via $e(x) = e^{2\pi i x}$ with normalized Lebesgue measure $dx$.  
For $z \in \D \setminus \{0\}$, let $I_z \subseteq \T$ be the closed arc centered at $z/|z|$ of normalized length $h_z = 1 - |z|$, and set $I_0 = \T$ (assigning direction $1$ to the origin). Note that the inner radial edge $\{|w| = |z|\}$ is included in $R(I_z)$, so $\mu(R(I_z))$ counts any atom at $z$. For a proper arc $I \subset \T$ and $z \in R(I)$, let $I_z^I \subseteq I$ be the subarc of length $h_z$ obtained by sliding $I_z$ just far enough to lie inside $I$ (and set $I_z^{\T} = I_z$). Finally, let $I_z^{\mathrm{nar}} = [y - (1-r)/32, y + (1-r)/32)$ for $z = r e(y)$, and define the box-swept boundary density and the Poisson balayage of $\mu$ by
\begin{equation}\label{eq:bmu-def}
b_\mu(x) = 16 \int_{\{z \in \D : x \in I_z^{\mathrm{nar}}\}} \frac{d\mu(z)}{1 - |z|},
\qquad
\mathcal{P}\mu(x) = \int_{\D} \frac{1 - |z|^2}{|e(x) - z|^2}\,d\mu(z),
\qquad x \in \T.
\end{equation}
Both $b_\mu$ and $\mathcal{P}\mu$ integrate over $\T$ to $M = \mu(\D)$. Our next main theorem gives six equivalent characterizations of $p$-Carleson measures for $\BMOA$.

\begin{theorem}\label{thm:bmoa}
Let $0 < p < \infty$ and let $\mu$ be a finite positive Borel measure on $\D$ with  $M = \mu(\D)$. The following   statements are equivalent:
\begin{enumerate}
\item[(i)] The inclusion mapping $J_\mu : \BMOA \to L^p(\mu)$ is bounded.
\item[(ii)] The inclusion mapping $J_\mu : \BMOA \to L^p(\mu)$ is compact.
\item[(iii)] The  integral satisfies
\begin{equation}\label{eq:bmoa-box}
\int_{\D} \left[\log\left(e + \frac{\mu\bigl(R(I_z)\bigr)}{1 - |z|}\right)\right]^p d\mu(z) < \infty.
\end{equation}
\item[(iv)] Uniformly over all arcs $I \subseteq \T$,
\begin{equation}\label{eq:bmoa-local}
\lim_{|I| \to 0} \int_{S(I)} \left[\log\left(e + \frac{\mu\bigl(R(I_z^I)\bigr)}{1 - |z|}\right)\right]^p d\mu(z) = 0.
\end{equation}
\item[(v)] There exists a nonnegative function $g \in L^p(\mu)$ such that
\begin{equation}\label{eq:bmoa-carleson-fact}
\int_{S(I)} e^{-g(z)}\,d\mu(z) \le M |I| \qquad \text{for every arc } I \subseteq \T.
\end{equation}
\item[(vi)] The boundary density $b_\mu$ in \eqref{eq:bmu-def} satisfies
\begin{equation}\label{eq:bmoa-cond}
\int_{\T} b_\mu(x) \bigl[\log\bigl(e + b_\mu(x)\bigr)\bigr]^p\,dx < \infty.
\end{equation}
\end{enumerate}
Moreover, \eqref{eq:bmoa-cond} remains valid with $b_\mu$ replaced by $\mathcal{P}\mu$, and \eqref{eq:bmoa-local} remains valid with $R(I_z^I)$ replaced by $R(I_z) \cap R(I)$.
\end{theorem}

The rest of the paper is organized as follows. In Section~2 we set up notation and prove the technical lemmas needed later. In Section~3 we prove the characterizations for the Bloch space, namely Theorem~\ref{thm:bloch} and Corollary~\ref{cor:bloch-p1}. In Section~4 we prove Theorem~\ref{thm:bmoa} for $\BMOA$.

\section{Preliminaries }

Identify $\T$ with $\R/\Z$ via $e(x) = e^{2\pi i x}$ with normalized Lebesgue measure $dx$, and let $\dist_{\T}(x, y) = \min_{k \in \Z} |x - y - k|$ denote circular distance in turns. For $z = r e(y) \in \D$ (with $y = 0$ when $z = 0$) and $t \ge 0$, set
\[
T(z) = \log_2 \frac{1}{1 - |z|}, \qquad h_t = 2^{-t}, \qquad \rho_t = \frac{h_t}{32}, \qquad L_t = \sqrt{1 + t}, \qquad L(z) = L_{T(z)}.
\]
For $x \in \T$ and $t \ge 0$, write $I_t(x) = [x - \rho_t, x + \rho_t) \subset \T$ (modulo $1$) and $S = S_t(x) = \{r e(y) \in \D : 1 - r \le h_t,\ y \in I_t(x)\}$, which coincides with the narrow Carleson box $S(2\pi x, h_t)$ in \eqref{eq:narrow-box}. Under the change of variables $\theta = 2\pi x$ and $h = 2^{-t}$, the parameter measure
\begin{equation}\label{eq:dlambda}
d\lambda(S) = \frac{dx\,dt}{2\rho_t} = \frac{8}{\pi \log 2}\,\frac{d\theta\,dh}{h^2}
\end{equation}
satisfies $\int_{\{x \in \T : y \in I_t(x)\}} \frac{dx}{2\rho_t} = 1$ for every $y \in \T$ and $t \ge 0$, and hence
\begin{equation}\label{eq:L-int}
\int_{z\in S  } \frac{d\lambda(S)}{L_t} = \int_0^{T(z)} \frac{dt}{\sqrt{1 + t}} = 2\bigl(L(z) - 1\bigr) \qquad (z \in \D).
\end{equation}
For a fixed odd function $v(u) = u$ or $v(u) = \sgn u$ on $(-1, 1)$ and a bounded Borel function $a : [0, \infty) \times \T \to \C$, define
\[
D_t a(y) = \frac{1}{2} \int_{-1}^{1} v(u)\,a(t, y - \rho_t u)\,du, \qquad P_s a(y) = \int_0^s D_\tau a(y)\,d\tau \qquad (t, s \ge 0,\ y \in \T).
\]

\begin{lemma}\label{lem:Dt-props}
Suppose that $a : [0, \infty) \times \T \to \C$ is a Borel function with $\|a\|_\infty \le 1$. Then there exists an absolute constant $C > 0$ such that for every $t \ge 0$:
\begin{enumerate}
\item[(i)] $\int_{\T} D_t a(y)\,dy = 0$ and $|D_t a(y)| \le 1$ for all $y \in \T$;
\item[(ii)] $|D_t a(y_1) - D_t a(y_2)| \le C \rho_t^{-1} \dist_{\T}(y_1, y_2)$ for all $y_1, y_2 \in \T$;
\item[(iii)] there exists a $1$-periodic function $A_t$ on $\R$ with $A_t' = D_t a$ almost everywhere and $\|A_t\|_\infty \le C \rho_t$;
\item[(iv)] whenever $\dist_{\T}(x, y) \le \rho_t$, we have $\sup_{0 \le s \le t} |P_s a(y) - P_s a(x)| \le C$.
\end{enumerate}
\end{lemma}

\begin{proof}
Define
\[
\psi_t(w) = \frac{1}{2\rho_t}\,v\!\left(\frac{w}{\rho_t}\right) \one_{(-\rho_t, \rho_t)}(w), \qquad w \in \R.
\]
Since $t \ge 0$, we have $\rho_t = 2^{-t} / 32 \le 1 / 32 < 1 / 2$. Hence the $1$-periodic function
\[
\widetilde{\psi}_t(w) = \sum_{k \in \Z} \psi_t(w + k)
\]
agrees with $\psi_t(w)$ on $[-1/2, 1/2)$. Substituting $w = \rho_t u$ in the definition of $D_t a(y)$ gives
\begin{align*}
D_t a(y)
&= \frac{1}{2} \int_{-1}^{1} v(u)\,a(t, y - \rho_t u)\,du \\
&= \int_{-\rho_t}^{\rho_t} \psi_t(w)\,a(t, y - w)\,dw
= \int_{\T} \widetilde{\psi}_t(w)\,a(t, y - w)\,dw.
\end{align*}

We first prove (i). Since $v$ is odd and $|v(u)| \le 1$ on $(-1, 1)$, we have
\[
\int_{\R} \psi_t(w)\,dw = \frac{1}{2} \int_{-1}^{1} v(u)\,du = 0
\]
and
\[
\|\psi_t\|_{L^1(\R)} = \frac{1}{2} \int_{-1}^{1} |v(u)|\,du \le 1.
\]
By Fubini's theorem and translation invariance on $\T$,
\begin{align*}
\int_{\T} D_t a(y)\,dy
&= \int_{\T} \widetilde{\psi}_t(w) \left(\int_{\T} a(t, y - w)\,dy\right) dw \\
&= \left(\int_{\T} \widetilde{\psi}_t(w)\,dw\right) \left(\int_{\T} a(t, \eta)\,d\eta\right) = 0.
\end{align*}
Also, for every $y \in \T$,
\[
|D_t a(y)|
\le \int_{-\rho_t}^{\rho_t} |\psi_t(w)|\,|a(t, y - w)|\,dw
\le \|a\|_\infty \|\psi_t\|_{L^1(\R)} \le 1.
\]
This proves (i).

We next prove (ii). View $a(t, \cdot)$ as a $1$-periodic function on $\R$. Given $y_1, y_2 \in \T$, choose $d \in [-1/2, 1/2]$ such that $y_1 - y_2 \equiv d \pmod 1$ and $|d| = \dist_{\T}(y_1, y_2)$. Since $a(t, y_1 - w) = a(t, y_2 + d - w)$, substituting $w' = w - d$ in the integral for $D_t a(y_1)$ gives
\[
D_t a(y_1)
= \int_{\R} \psi_t(w)\,a(t, y_2 + d - w)\,dw
= \int_{\R} \psi_t(w' + d)\,a(t, y_2 - w')\,dw'.
\]
Subtracting $D_t a(y_2) = \int_{\R} \psi_t(w)\,a(t, y_2 - w)\,dw$ and using $\|a\|_\infty \le 1$, we obtain
\[
|D_t a(y_1) - D_t a(y_2)|
\le \int_{\R} |\psi_t(w + d) - \psi_t(w)|\,dw.
\]
We claim that for every $d \in \R$ and both choices of $v$,
\[
\int_{\R} |\psi_t(w + d) - \psi_t(w)|\,dw \le \frac{2|d|}{\rho_t}.
\]
By changing $w$ to $w - d$ if needed, we may assume $d > 0$. If $v(u) = \sgn u$, then $\psi_t = (2\rho_t)^{-1}(\one_{(0, \rho_t)} - \one_{(-\rho_t, 0)})$. For any bounded interval $(a, b) \subset \R$, the difference $\one_{(a, b)}(w + d) - \one_{(a, b)}(w)$ is nonzero on at most two intervals of length at most $d$, so $\int_{\R} |\one_{(a, b)}(w + d) - \one_{(a, b)}(w)|\,dw \le 2d$. By the triangle inequality,
\[
\int_{\R} |\psi_t(w + d) - \psi_t(w)|\,dw
\le \frac{1}{2\rho_t}(2d + 2d)
= \frac{2d}{\rho_t}.
\]
If $v(u) = u$, then $\psi_t(w) = \frac{w}{2\rho_t^2} \one_{(-\rho_t, \rho_t)}(w)$ and $|\psi_t(w)| \le \frac{1}{2\rho_t}$. When $d \ge 2\rho_t$, we have
\[
\int_{\R} |\psi_t(w + d) - \psi_t(w)|\,dw
\le 2\|\psi_t\|_{L^1(\R)} = 1 < \frac{2d}{\rho_t}.
\]
When $0 < d < 2\rho_t$, the integrand vanishes outside $(-\rho_t - d, \rho_t)$. Splitting this interval into $(-\rho_t - d, -\rho_t)$, $(-\rho_t, \rho_t - d)$, and $(\rho_t - d, \rho_t)$, we obtain
\begin{align*}
\int_{\R} |\psi_t(w + d) - \psi_t(w)|\,dw
&= \int_{-\rho_t - d}^{-\rho_t} |\psi_t(w + d)|\,dw
+ \int_{-\rho_t}^{\rho_t - d} \frac{d}{2\rho_t^2}\,dw
+ \int_{\rho_t - d}^{\rho_t} |\psi_t(w)|\,dw \\
&\le \frac{d}{2\rho_t} + \frac{d(2\rho_t - d)}{2\rho_t^2} + \frac{d}{2\rho_t}
\le \frac{2d}{\rho_t}.
\end{align*}
In both cases,
\[
|D_t a(y_1) - D_t a(y_2)| \le \frac{2}{\rho_t}\,\dist_{\T}(y_1, y_2),
\]
which proves (ii).

For (iii), define
\[
\Psi_t(w) = \int_{-\infty}^{w} \psi_t(\xi)\,d\xi, \qquad w \in \R.
\]
Since $\psi_t$ vanishes outside $(-\rho_t, \rho_t)$ and has integral $0$, we have $\Psi_t(w) = 0$ for all $w \le -\rho_t$ and for all $w \ge \rho_t$. For $w \in (-\rho_t, \rho_t)$,
\[
|\Psi_t(w)| \le \int_{-\rho_t}^{w} |\psi_t(\xi)|\,d\xi \le \|\psi_t\|_{L^1(\R)} \le 1,
\]
so $\|\Psi_t\|_{L^1(\R)} \le 2\rho_t$. Let $\widetilde{\Psi}_t(w) = \sum_{k \in \Z} \Psi_t(w + k)$ be the $1$-periodic extension of $\Psi_t$, and set
\[
A_t(y) = \int_{\T} \widetilde{\Psi}_t(w)\,a(t, y - w)\,dw = \int_{\T} \widetilde{\Psi}_t(y - \eta)\,a(t, \eta)\,d\eta, \qquad y \in \R.
\]
Then $A_t$ is $1$-periodic and satisfies
\[
|A_t(y)| \le \|a\|_\infty \int_{\T} |\widetilde{\Psi}_t(w)|\,dw = \|a\|_\infty \|\Psi_t\|_{L^1(\R)} \le 2\rho_t.
\]
Since $\widetilde{\Psi}_t$ is absolutely continuous with $\widetilde{\Psi}_t' = \widetilde{\psi}_t$ almost everywhere, for every $y \in \R$ we have $$\widetilde{\Psi}_t(y - \eta) - \widetilde{\Psi}_t(-\eta) = \int_0^y \widetilde{\psi}_t(s - \eta)\,ds.$$ 
 Applying Fubini's theorem gives
\begin{align*}
A_t(y) - A_t(0)
&= \int_{\T} \left(\int_0^y \widetilde{\psi}_t(s - \eta)\,ds\right) a(t, \eta)\,d\eta \\
&= \int_0^y \left(\int_{\T} \widetilde{\psi}_t(s - \eta)\,a(t, \eta)\,d\eta\right) ds
= \int_0^y D_t a(s)\,ds.
\end{align*}
Hence $A_t' = D_t a$ almost everywhere on $\R$, proving (iii).

For (iv), suppose that $\dist_{\T}(x, y) \le \rho_t$ and $0 \le s \le t$. Using (ii) for each $\tau \in [0, s]$ and $\rho_\tau = 2^{-\tau} / 32$, we obtain
\begin{align*}
|P_s a(y) - P_s a(x)|
&\le \int_0^s |D_\tau a(y) - D_\tau a(x)|\,d\tau \\
&\le \int_0^t \frac{2}{\rho_\tau}\,\dist_{\T}(x, y)\,d\tau
\le 2 \rho_t \int_0^t \frac{d\tau}{\rho_\tau} \\
&= 2 \cdot 2^{-t} \int_0^t 2^{\tau}\,d\tau
= 2 \cdot 2^{-t}\,\frac{2^t - 1}{\log 2}
\le \frac{2}{\log 2}.
\end{align*}
Taking $C = 2 / \log 2$  completes the proof of (i)--(iv).
\end{proof}

\begin{lemma}\label{lem:bloch-rep}
Let $v(u) = u$ or $v(u) = \sgn u$, and write $z = r e^{2\pi i y} \in \D$. There exists an absolute constant $C > 0$ such that:
\begin{enumerate}
\item[\textup{(i)}] For every $f \in \B$ with $\|f\|_{\B} \le 1$, there exists a complex Borel function $a$ on $[0, \infty) \times \T$ with $\|a\|_\infty \le C$ such that $|f(z) - P_{T(z)} a(y)| \le C$ for all $z \in \D$.
\item[\textup{(ii)}] For every real Borel function $a$ on $[0, \infty) \times \T$ with $\|a\|_\infty \le 1$, there exists a analytic function $F_a \in \B$ with $F_a(0) = 0$ such that $\|F_a\|_{\B} \le C$ and $|\RePart F_a(z) - P_{T(z)} a(y)| \le C$ for all $z \in \D$.
\end{enumerate}
\end{lemma}

\begin{proof}
Set $c = \pi / 16$, so that $2\pi \rho_t = c h_t$.

We first prove (i). Let $f \in \B$ with $\|f\|_{\B} \le 1$, and define
\[
a_0(t, x) = h_t w f'(w), \qquad w = e^{-h_t} e^{2\pi i x}, \qquad (t, x) \in [0, \infty) \times \T.
\]
Since $0 < h_t \le 1$, concavity of $h \mapsto 1 - e^{-h}$ on $[0, 1]$ gives
\[
1 - |w|^2 = 1 - e^{-2 h_t} \ge 1 - e^{-h_t} \ge (1 - e^{-1}) h_t.
\]
Using $(1 - |w|^2)|f'(w)| \le \|f\|_{\B} \le 1$, we get
\[
|a_0(t, x)| = h_t |w| |f'(w)| \le \frac{h_t}{1 - |w|^2} \le \frac{1}{1 - e^{-1}},
\]
so $\|a_0\|_\infty \le (1 - e^{-1})^{-1}$.

Now fix $z = r e^{2\pi i y} \in \D$ with $d = 1 - r \in (0, 1]$. For $u \in (-1, 1)$ and $h \in (0, 1]$, set
\[
w_u(h) = \exp\bigl(-(1 + icu) h\bigr) e^{2\pi i y}.
\]
When $h = h_s$ and $x = y - \rho_s u$, since $2\pi \rho_s = c h_s$, we have
\[
e^{-h_s} e^{2\pi i x} = e^{-h_s} e^{-i c u h_s} e^{2\pi i y} = w_u(h_s).
\]
Differentiating $f(w_u(h))$ with respect to $h$ gives
\[
\frac{d}{dh} f\bigl(w_u(h)\bigr) = -(1 + icu)\, w_u(h) f'\bigl(w_u(h)\bigr).
\]
Since $a_0$ is bounded and $T(z) = \log_2(1/d) < \infty$, we may change the order of integration in $P_{T(z)} a_0(y)$ and make the substitution $h = h_s = 2^{-s}$. As $s$ runs from $0$ to $T(z)$, $h$ runs from $1$ to $d$, and $h_s\,ds = -dh / \log 2$. Hence
\begin{align*}
P_{T(z)} a_0(y)
&= \frac{1}{2} \int_{-1}^{1} v(u) \left(\int_0^{T(z)} h_s w_u(h_s) f'\bigl(w_u(h_s)\bigr)\,ds\right) du \\
&= \frac{1}{2\log 2} \int_{-1}^{1} v(u) \left(\int_d^1 w_u(h) f'\bigl(w_u(h)\bigr)\,dh\right) du \\
&= \frac{1}{2\log 2} \int_{-1}^{1} \frac{v(u)}{1 + icu} \Bigl(f\bigl(w_u(d)\bigr) - f\bigl(w_u(1)\bigr)\Bigr)\,du.
\end{align*}
We estimate the two boundary values inside the integral. At $h = 1$, we have $|w_u(1)| = e^{-1}$, so
\[
\bigl|f\bigl(w_u(1)\bigr)\bigr|
\le |f(0)| + \int_0^{e^{-1}} \frac{dt}{1 - t^2}
= |f(0)| + \frac{1}{2}\log\frac{1 + e^{-1}}{1 - e^{-1}}
\le 2.
\]
At $h = d$, using $|e^{-icud} - 1| \le c d$ and $0 \le e^{-d} - (1 - d) \le d^2 / 2 \le d$, we have
\[
\bigl|w_u(d) - z\bigr|
\le e^{-d}\bigl|e^{-icud} - 1\bigr| + \bigl|e^{-d} - (1 - d)\bigr|
\le (1 + c) d.
\]
Both points $z$ and $w_u(d)$ lie in the closed disc $\{|\xi| \le e^{-d}\}$ because $|z| = 1 - d \le e^{-d} = |w_u(d)|$. By convexity of this disc, every point $\xi$ on the line segment joining $z$ to $w_u(d)$ satisfies $|\xi| \le e^{-d}$, and thus
\[
1 - |\xi|^2 \ge 1 - e^{-2d} \ge 1 - e^{-d} \ge (1 - e^{-1}) d.
\]
Integrating $|f'(\xi)| \le (1 - |\xi|^2)^{-1}$ along this segment gives
\[
\bigl|f\bigl(w_u(d)\bigr) - f(z)\bigr| \le \frac{|w_u(d) - z|}{(1 - e^{-1}) d} \le \frac{1 + c}{1 - e^{-1}}.
\]
Writing $$f(w_u(d)) - f(w_u(1)) = f(z) + \bigl(f(w_u(d)) - f(z)\bigr) - f(w_u(1)),$$ 
 we get
 $$P_{T(z)} a_0(y) = c_v f(z) + O(1),$$ where
\[
c_v = \frac{1}{2\log 2} \int_{-1}^{1} \frac{v(u)}{1 + icu}\,du
= \frac{1}{2\log 2} \int_{-1}^{1} \frac{v(u) - ic u v(u)}{1 + c^2 u^2}\,du.
\]
Since $v$ is odd, the real part integrates to $0$. Since $u v(u) > 0$ for all $u \in (-1, 1) \setminus \{0\}$, we obtain
\[
c_v = -\frac{ic}{2\log 2} \int_{-1}^{1} \frac{u v(u)}{1 + c^2 u^2}\,du \ne 0.
\]
Setting $a = a_0 / c_v$ gives $\|a\|_\infty \le |c_v|^{-1}(1 - e^{-1})^{-1}$ and $|f(z) - P_{T(z)} a(y)| \le C$, which proves (i).

We now prove (ii). Let $a$ be real with $\|a\|_\infty \le 1$, and write $g_t = D_t a$. Define
\[
F_t(z) = \int_{\T} S(z, x)\,g_t(x)\,dx,
\qquad
S(z, x) = \frac{e^{2\pi i x} + z}{e^{2\pi i x} - z},
\qquad
F_a(z) = \int_0^{\infty} F_t(z)\,dt.
\]
Fix $z = r e^{2\pi i y} \in \D$ with $d = 1 - r$, and write $s = \dist_{\T}(x, y) \in [0, 1/2]$. Then $|e^{2\pi i x} - z| \asymp d + s$ uniformly on $\D \times \T$. Direct differentiation gives
\[
\partial_x S(z, x) = -\frac{4\pi i z e^{2\pi i x}}{(e^{2\pi i x} - z)^2},
\qquad
\partial_z S(z, x) = \frac{2 e^{2\pi i x}}{(e^{2\pi i x} - z)^2},
\]
and
\[
\partial_x \partial_z S(z, x) = -\frac{4\pi i e^{2\pi i x}(e^{2\pi i x} + z)}{(e^{2\pi i x} - z)^3}.
\]
Therefore, there is an absolute constant $C_1 > 0$ such that
\[
|\partial_x S(z, x)| \le \frac{C_1}{(d + s)^2},
\qquad
|\partial_x \partial_z S(z, x)| \le \frac{C_1}{(d + s)^3}.
\]
Let $A_t$ be the $1$-periodic primitive of $g_t$ from Lemma~\ref{lem:Dt-props}(iii), so that $A_t' = g_t$ and $\|A_t\|_\infty \le C \rho_t$. Integrating by parts on $\T$ gives
\[
F_t(z) = -\int_{\T} \partial_x S(z, x)\,A_t(x)\,dx,
\qquad
F_t'(z) = -\int_{\T} \partial_x \partial_z S(z, x)\,A_t(x)\,dx.
\]
Using the two kernel bounds above and symmetry in $s = \dist_{\T}(x, y)$, we obtain
\begin{equation}\label{eq:Ft-small}
\begin{aligned}
|F_t(z)| + d |F_t'(z)|
&\le C_2 \rho_t \int_0^{1/2} \left(\frac{1}{(d + s)^2} + \frac{d}{(d + s)^3}\right) ds \\
&\le C_2 \rho_t \left(\frac{1}{d} + \frac{1}{2d}\right)
= \frac{C_3 \rho_t}{d}.
\end{aligned}
\end{equation}
Since $\int_0^\infty \rho_t\,dt = (32\log 2)^{-1} < \infty$, the integral defining $F_a$ converges uniformly on compact subsets of $\D$. Thus $F_a$ is analytic on $\D$, $F_a'(z) = \int_0^\infty F_t'(z)\,dt$, and $$F_a(0) = \int_0^\infty \bigl(\int_{\T} g_t(x)\,dx\bigr)\,dt = 0$$
 by Lemma~\ref{lem:Dt-props}(i).

Next, suppose $\rho_t \ge d$. By Cauchy's theorem, $$\int_{\T} \partial_z S(z, x)\,dx = \frac{1}{\pi i}\oint_{\T} (\zeta - z)^{-2}\,d\zeta = 0.$$ Also, since $g_t$ is real, $\RePart F_t(z)$ is the Poisson integral of $g_t$, and the Poisson kernel $P_z(x) = (1 - |z|^2)|e^{2\pi i x} - z|^{-2}$ has integral $1$ on $\T$. Subtracting the constant $g_t(y)$ inside both integrals gives
\[
F_t'(z) = \int_{\T} \frac{2 e^{2\pi i x}}{(e^{2\pi i x} - z)^2}\bigl(g_t(x) - g_t(y)\bigr)\,dx,
\]
and
\[
\RePart F_t(z) - g_t(y) = \int_{\T} \frac{1 - |z|^2}{|e^{2\pi i x} - z|^2}\bigl(g_t(x) - g_t(y)\bigr)\,dx.
\]
By Lemma~\ref{lem:Dt-props}(i)--(ii), we have $|g_t(x) - g_t(y)| \lesssim \min(1, s / \rho_t)$. Since $d|\partial_z S(z, x)| + P_z(x) \lesssim d (d + s)^{-2}$, splitting the $s$-integral at $s = d$ and $s = \rho_t$ gives
\begin{equation}\label{eq:Ft-large}
\begin{aligned}
d |F_t'(z)| + |\RePart F_t(z) - g_t(y)|
&\le C_4 d \int_0^{1/2} \frac{\min(1, s/\rho_t)}{(d + s)^2}\,ds \\
&\le C_4 d \left(\int_0^d \frac{s/\rho_t}{d^2}\,ds + \int_d^{\rho_t} \frac{ds}{\rho_t s} + \int_{\rho_t}^{\infty} \frac{ds}{s^2}\right) \\
&= C_4 d \left(\frac{1}{2\rho_t} + \frac{1}{\rho_t}\log\frac{\rho_t}{d} + \frac{1}{\rho_t}\right)
\le \frac{C_5 d}{\rho_t} \left(1 + \log\frac{\rho_t}{d}\right).
\end{aligned}
\end{equation}

Set $t_0 = \max\bigl(0, \log_2(1 / (32 d))\bigr)$. Then $\rho_t \ge d$ for $0 \le t < t_0$ , while $\rho_t / d \le 2^{-(t - t_0)}$ for $t \ge t_0$. Integrating \eqref{eq:Ft-large} over $0 \le t < t_0$ and \eqref{eq:Ft-small} over $t \ge t_0$, we get
\begin{align*}
d |F_a'(z)|
&\le \int_0^{t_0} d |F_t'(z)|\,dt + \int_{t_0}^{\infty} d |F_t'(z)|\,dt \\
&\le C_5 \int_0^{\infty} 2^{-u}(1 + u \log 2)\,du + C_3 \int_0^{\infty} 2^{-v}\,dv
\le C_6,
\end{align*}
and in the same way, since $P_{t_0} a(y) = \int_0^{t_0} g_t(y)\,dt$,
\[
|\RePart F_a(z) - P_{t_0} a(y)|
\le \int_0^{t_0} |\RePart F_t(z) - g_t(y)|\,dt + \int_{t_0}^{\infty} |F_t(z)|\,dt
\le C_6.
\]
From $d |F_a'(z)| \le C_6$ and $F_a(0) = 0$ it follows that $\|F_a\|_{\B} \le 2 C_6$. Finally, since $T(z) = \log_2(1/d)$ and $t_0 = \max(0, T(z) - 5)$, we have $|T(z) - t_0| \le 5$. Because $|D_t a(y)| \le 1$ for all $t \ge 0$, we conclude that
\[
|P_{T(z)} a(y) - P_{t_0} a(y)| \le |T(z) - t_0| \le 5,
\]
and the triangle inequality gives $|\RePart F_a(z) - P_{T(z)} a(y)| \le C_6 + 5$. This proves (ii).
\end{proof}

We now pass from $P_t a$ to box integrals with the two kernels on $S = S_t(x)$:
\begin{equation}\label{eq:kernel-k}
k_S(w) = \frac{1}{L_t} + \frac{1 - \overline{e(x)} w}{h_t},
\qquad
k_S^{\pm}(w) = \frac{1}{L_t} + i\bigl(\one_{S_-}(w) - \one_{S_+}(w)\bigr),
\qquad w \in S.
\end{equation}
For $K \in \{k, k^\pm\}$ and a bounded Borel function $a(S) = a(t, x)$, put $$\mathcal{T}_K a(z) = \int_{z\in S  } a(S) K_S(z)\,d\lambda(S).$$

\begin{lemma}\label{lem:TK-rep}
Let $K \in \{k, k^\pm\}$. There exists an absolute constant $C > 0$ such that:
\begin{enumerate}
\item[(i)] For every $f \in \B$ with $\|f\|_{\B} \le 1$, there exists a complex Borel function $a$ with $\|a\|_\infty \le C$ such that $|f(z) - \mathcal{T}_K a(z)| \le C L(z)$ for all $z \in \D$.
\item[(ii)] For every complex Borel function $a$ with $\|a\|_\infty \le 1$, there exists $F_a \in \B$ with $\|F_a\|_{\B} \le C$ such that $|\RePart F_a(z) - \RePart \mathcal{T}_K a(z)| \le C L(z)$ for all $z \in \D$.
\end{enumerate}
\end{lemma}

\begin{proof}
Fix $z = r e(y) \in S = S_t(x)$ and put $d = 1 - r$, $c = \pi / 16$, and $u = (y - x) / \rho_t \in [-1, 1)$. Since $z \in S$, we have $0 < d \le h_t \le 1$. Because $\rho_t = h_t / 32$, we have $2\pi \rho_t = c h_t$, and hence
\[
\overline{e(x)} z = r e^{2\pi i (y - x)} = (1 - d) e^{i c h_t u}.
\]
For every real number $\alpha$, we have
\[
|e^{i\alpha} - (1 + i\alpha)|
= \left|\int_0^{\alpha} i(e^{i\theta} - 1)\,d\theta\right|
\le \int_0^{|\alpha|} \theta\,d\theta
= \frac{\alpha^2}{2}.
\]
Applying this with $\alpha = c h_t u$  gives $|e^{i c h_t u} - (1 + i c h_t u)| \le \frac{c^2}{2} h_t^2$. Writing
\begin{align*}
\frac{1 - \overline{e(x)} z}{h_t}
&= \frac{1 - (1 - d)(1 + i c h_t u)}{h_t}
- \frac{1 - d}{h_t}\bigl(e^{i c h_t u} - 1 - i c h_t u\bigr) \\
&= -i c u + \frac{d}{h_t} + i c d u
- \frac{1 - d}{h_t}\bigl(e^{i c h_t u} - 1 - i c h_t u\bigr),
\end{align*}
and noting that $d \le d / h_t$, \begin{align*}
\left|\frac{d}{h_t} + icdu - \frac{1-d}{h_t}\bigl(e^{ich_t u} - 1 - ich_t u\bigr)\right|
&\le \frac{d}{h_t} + c d |u| + \frac{1-d}{h_t}\bigl|e^{ich_t u} - 1 - ich_t u\bigr| \\
&\le \frac{d}{h_t} + c\frac{d}{h_t} + \frac{1}{h_t}\cdot\frac{(ch_t|u|)^2}{2} \\
&\le (1+c)\frac{d}{h_t} + \frac{c^2}{2}h_t \\
&\le 2\left(h_t + \frac{d}{h_t}\right).
\end{align*}
     Substituting this into \eqref{eq:kernel-k} gives
\begin{equation}\label{eq:kS-expand}
k_S(z) = \frac{1}{L_t} - i c u + O\left(h_t + \frac{d}{h_t}\right),
\qquad
\RePart k_S(z) = \frac{1}{L_t} + \frac{1 - r \cos(c h_t u)}{h_t} \ge \frac{1}{L_t},
\end{equation}
where the inequality holds because $0 \le r < 1$ and $\cos(c h_t u) \le 1$.

For the kernel $k_S^\pm$, note that $z \in S_-$ when $u \in [-1, 0)$ , while $z \in S_+$ when $u \in (0, 1)$. Thus, for all $u \ne 0$,
\[
k_S^\pm(z) = \frac{1}{L_t} - i \sgn u.
\]
Hence, for both $K = k$ and $K = k^\pm$, we can write
\[
K_S(z) = -i c' v(u) + E_K(S, z) \qquad (u \ne 0),
\]
where $(c', v) = (c, u)$ for $K = k$ and $(c', v) = (1, \sgn u)$ for $K = k^\pm$, and the remainder satisfies
\[
|E_K(S, z)| \le \frac{1}{L_t} + C_0\left(h_t + \frac{d}{h_t}\right) \qquad (u \ne 0)
\]
for an absolute constant $C_0$ (for example, $C_0 = 2$).

Now fix $z = r e(y) \in \D$. A box $S_t(x)$ contains $z$ if and only if $0 \le t \le T(z)$ and $y \in I_t(x)$.  Making the change of variable $x = y - \rho_t u$ , we obtain
\begin{align*}
\int_{S \ni z} a(S)\bigl(-i c' v(u)\bigr)\,d\lambda(S)
&= -i c' \int_0^{T(z)} \left(\frac{1}{2} \int_{-1}^{1} v(u)\,a(t, y - \rho_t u)\,du\right) dt \\
&= -i c' \int_0^{T(z)} D_t a(y)\,dt
= -i c' P_{T(z)} a(y).
\end{align*}
For the remainder term, using $\int_{\{x \in \T : y \in I_t(x)\}} \frac{dx}{2\rho_t} = 1$ for each $t$, together with $d = 1 - r = 2^{-T(z)}$, we compute
\[
\int_0^{T(z)} h_t\,dt
= \int_0^{T(z)} 2^{-t}\,dt
= \frac{1 - 2^{-T(z)}}{\log 2}
\le \frac{1}{\log 2},
\]
\[
\int_0^{T(z)} \frac{d}{h_t}\,dt
= 2^{-T(z)} \int_0^{T(z)} 2^t\,dt
= 2^{-T(z)}\,\frac{2^{T(z)} - 1}{\log 2}
\le \frac{1}{\log 2},
\]
and $$\int_0^{T(z)} L_t^{-1}\,dt = 2(L(z) - 1) \le 2 L(z).$$ Since $L(z) = \sqrt{1 + T(z)} \ge 1$, combining these bounds gives
\begin{align*}
\bigl|\mathcal{T}_K a(z) + i c' P_{T(z)} a(y)\bigr|
&= \left|\int_{S \ni z} a(S) E_K(S, z)\,d\lambda(S)\right| \\
&\le \|a\|_\infty \int_0^{T(z)} \left(\frac{1}{L_t} + C_0 h_t + C_0 \frac{d}{h_t}\right) dt \\
&\le \|a\|_\infty \left(2 L(z) + \frac{2 C_0}{\log 2}\right)
\le C_1 \|a\|_\infty L(z).
\end{align*}

To prove (i), let $f \in \B$ satisfy $\|f\|_{\B} \le 1$. By Lemma~\ref{lem:bloch-rep}(i), there exists a bounded Borel function $\widetilde{a}$ with $\|\widetilde{a}\|_\infty \le C_2$ such that $|f(z) - P_{T(z)} \widetilde{a}(y)| \le C_2$ for all $z = r e(y) \in \D$. Set $a = \frac{i}{c'} \widetilde{a}$. Then $\|a\|_\infty \le C_2 / c'$ and $-i c' a = \widetilde{a}$, so $$-i c' P_{T(z)} a(y) = P_{T(z)} \widetilde{a}(y).$$ Using $L(z) \ge 1$, we get
\begin{align*}
|f(z) - \mathcal{T}_K a(z)|
&\le |f(z) - P_{T(z)} \widetilde{a}(y)| + \bigl|\mathcal{T}_K a(z) + i c' P_{T(z)} a(y)\bigr| \\
&\le C_2 + \frac{C_1 C_2}{c'} L(z)
\le \left(C_2 + \frac{C_1 C_2}{c'}\right) L(z),
\end{align*}
which proves (i).

To prove (ii), let $a$ be a complex Borel function with $\|a\|_\infty \le 1$, and put $a_1 = \ImPart a$. Then $a_1$ is real-valued with $\|a_1\|_\infty \le 1$. Because $v$ is real-valued and $\RePart(-i w) = \ImPart w$ for every $w \in \C$, we have
\[
\RePart\bigl(-i c' P_{T(z)} a(y)\bigr) = c' P_{T(z)} a_1(y).
\]
By Lemma~\ref{lem:bloch-rep}(ii), there exists $F_1 \in \B$ with $\|F_1\|_{\B} \le C_2$ such that $|\RePart F_1(z) - P_{T(z)} a_1(y)| \le C_2$ for all $z \in \D$. Setting $F_a = c' F_1$ gives $\|F_a\|_{\B} \le c' C_2 \le C_2$ and
\begin{align*}
|\RePart F_a(z) - \RePart \mathcal{T}_K a(z)|
&\le c' |\RePart F_1(z) - P_{T(z)} a_1(y)|
+ \bigl|\RePart\bigl(\mathcal{T}_K a(z) + i c' P_{T(z)} a(y)\bigr)\bigr| \\
&\le c' C_2 + C_1 L(z)
\le (c' C_2 + C_1) L(z),
\end{align*}
which proves (ii).
\end{proof}

For a measurable function $g$ on $\D$, denote $D_g(u) = \mu(\{z \in \D : |g(z)| > u\})$ for $u > 0$. We consider the exponential tail condition
\begin{equation}\label{eq:exp-dist}
D_g(u) \le C \int_{\D} \exp\left(-c\,\frac{u}{L(z)}\right) d\mu(z), \qquad u > 0.
\end{equation}
Whenever $g$ satisfies \eqref{eq:exp-dist}, Tonelli's theorem and the substitution $w = c u / L(z)$ give, for every $0 < p < \infty$,
\begin{align}
\int_{\D} |g(z)|^p\,d\mu(z)
&= \int_0^\infty p u^{p-1} D_g(u)\,du \nonumber \\
&\le C \int_{\D} \left(\int_0^\infty p u^{p-1} \exp\left(-c\,\frac{u}{L(z)}\right) du\right) d\mu(z)
\lesssim \int_{\D} L(z)^p\,d\mu(z). \label{eq:dist-to-Lp}
\end{align}

\begin{lemma}\label{lem:dyadic-blocks}
For each integer $j \ge 0$, set $N_j = [2^j - 1, 2^{j+1} - 1)$ and $E_j = \{z \in \D : L(z)^2 \ge 2^j\}$. Suppose that $R_j \ge 0$ vanishes $\mu$-almost everywhere outside $E_j$, and that there exist constants $C, c > 0$ such that
\begin{equation}\label{eq:block-tail}
D_{R_j}(u) \le C \exp\left(-\frac{c u^2}{2^j}\right) \mu(E_j), \qquad u > 0,\ j \ge 0.
\end{equation}
Then $R = \sum_{j=0}^{\infty} R_j$ satisfies \eqref{eq:exp-dist}.
\end{lemma}

\begin{proof}
First assume $0 < u < 1$. Since $L(z) = \sqrt{1 + T(z)} \ge 1$ for all $z \in \D$, we have $u / L(z) < 1$. Thus $1 \le e \exp(-u / L(z))$, and integrating against $d\mu(z)$ gives
\[
D_R(u) \le \mu(\D) \le e \int_{\D} \exp\left(-\frac{u}{L(z)}\right) d\mu(z).
\]

Now assume $u \ge 1$, and let $m \ge 0$ be the integer satisfying $2^m \le u^2 < 2^{m+1}$. Because $E_j \subseteq E_{m+1}$ for all $j \ge m + 1$, every $R_j$ with $j \ge m + 1$ vanishes $\mu$-almost everywhere on $\D \setminus E_{m+1}$. Thus $R = \sum_{j=0}^{m} R_j$ $\mu$-almost everywhere on $\D \setminus E_{m+1}$. For $0 \le j \le m$, define
\[
u_j = (1 - 2^{-1/4}) u\, 2^{-(m - j)/4}.
\]
Setting $r = m - j$, we have
\[
\sum_{j=0}^{m} u_j
= (1 - 2^{-1/4}) u \sum_{r=0}^{m} 2^{-r/4}
< (1 - 2^{-1/4}) u \cdot \frac{1}{1 - 2^{-1/4}}
= u.
\]
Hence, if $\sum_{j=0}^{m} R_j(z) > u$, then $R_j(z) > u_j$ for at least one $j \in \{0, \dots, m\}$. Also, since $2^{m/2} \le u$, we have
\[
\frac{u_j^2}{2^j}
= (1 - 2^{-1/4})^2 \frac{u^2 \cdot 2^{-(m - j)/2}}{2^j}
= (1 - 2^{-1/4})^2 \frac{u^2}{2^{m/2} \cdot 2^{j/2}}
\ge (1 - 2^{-1/4})^2 \frac{u}{2^{j/2}}.
\]
Put $c' = c (1 - 2^{-1/4})^2$. By the union bound and \eqref{eq:block-tail}, we obtain
\begin{align*}
D_R(u)
&\le \mu(E_{m+1}) + \sum_{j=0}^{m} D_{R_j}(u_j) \\
&\le \mu(E_{m+1}) + C \sum_{j=0}^{m} \exp\left(-\frac{c' u}{2^{j/2}}\right) \mu(E_j).
\end{align*}

We bound the right-hand side by writing both terms as integrals against $d\mu(z)$ and estimating the integrand at each point $z \in \D$. For $z \in E_{m+1}$, we have $L(z)^2 \ge 2^{m+1} > u^2$, so $u / L(z) < 1$ and hence
\[
\one_{E_{m+1}}(z) \le e \exp\left(-\frac{u}{L(z)}\right).
\]
Next, fix any $z \in \D$ and let $k = \lfloor \log_2 L(z)^2 \rfloor \ge 0$, so that $2^k \le L(z)^2 < 2^{k+1}$. Note that $z \in E_j$ if and only if $j \le k$. Set $k_0 = \min(m, k)$ and $w = u / 2^{k_0 / 2}$. Since $2^{k_0 / 2} \le 2^{m / 2} \le u$ and $2^{k_0 / 2} \le 2^{k / 2} \le L(z)$, we have
\[
w \ge 1 \qquad\text{and}\qquad w \ge \frac{u}{L(z)}.
\]
Writing $i = k_0 - j$ and using the elementary inequality $2^{i/2} = (1 + (\sqrt{2} - 1))^i \ge 1 + (\sqrt{2} - 1) i$ for all $i \ge 0$, we obtain
\begin{align*}
\sum_{j=0}^{k_0} \exp\left(-\frac{c' u}{2^{j/2}}\right)
&= \sum_{i=0}^{k_0} \exp\bigl(-c' w 2^{i/2}\bigr) \\
&\le \exp(-c' w) \sum_{i=0}^{\infty} \exp\bigl(-c' w (\sqrt{2} - 1) i\bigr) \\
&\le \exp\left(-\frac{c' u}{L(z)}\right) \sum_{i=0}^{\infty} \exp\bigl(-c' (\sqrt{2} - 1) i\bigr)
= C_1 \exp\left(-\frac{c' u}{L(z)}\right),
\end{align*}
where $C_1 = \bigl(1 - \exp(-c'(\sqrt{2} - 1))\bigr)^{-1}$.

Since $\mu(E_j) = \int_{\D} \one_{E_j}(z)\,d\mu(z)$, for each $z \in \mathbb{D}$ we have $\mathbf{1}_{E_j}(z) = 0$ whenever $j > k_0$, and hence
\[
\sum_{j=0}^{\infty} \exp\!\left(-\frac{c'u}{2^{j/2}}\right)\mu(E_j)
= \int_{\mathbb{D}} \sum_{j=0}^{k_0} \exp\!\left(-\frac{c'u}{2^{j/2}}\right)\mathbf{1}_{E_j}(z)\, d\mu(z)
\le C_1 \int_{\mathbb{D}} \exp\!\left(-\frac{c'u}{L(z)}\right) d\mu(z).
\]. Therefore,
\[
D_R(u)
\le \int_{\D} \left[e \exp\left(-\frac{u}{L(z)}\right) + C C_1 \exp\left(-\frac{c' u}{L(z)}\right)\right] d\mu(z),
\]
which proves \eqref{eq:exp-dist}.
\end{proof}

For a bounded Borel function $X(S, z)$ on $\{(S, z) : z \in S\}$, consider the partial integral
\[
Y_v(z) = \int_0^{\min(v, T(z))} \int_{\{x \in \T : y \in I_s(x)\}} X(S_s(x), z)\,\frac{dx}{2\rho_s}\,ds, \qquad v \ge 0.
\]

\begin{lemma}\label{lem:centered-box}
Let $\mu$ be a finite positive Borel measure on $\D$, and let $X(S, z)$ be a Borel function on $\{(S, z) : z \in S\}$ satisfying $|X(S, z)| \le B$, $\int_S X(S, z)\,d\mu(z) = 0$ for every box $S = S_s(x)$, and
\begin{equation}\label{eq:osc-cond}
\sup_{z, z' \in S_s(x)} \bigl|\bigl(Y_s(z) - Y_a(z)\bigr) - \bigl(Y_s(z') - Y_a(z')\bigr)\bigr| \le B
\end{equation}
for all $0 \le a \le s$ and $x \in \T$. Then $\sup_{v \ge 0} |Y_v|$ satisfies \eqref{eq:exp-dist} with constants depending only on $B$.
\end{lemma}

\begin{proof}
Splitting $X$ into its real and imaginary parts , we may assume that $X$ is real-valued. Replacing $B$ by $\max(B, 1)$ if needed, we may also assume $B \ge 1$.

Fix $0 \le a < b'$, put $D_s^* = \{z \in \D : T(z) > s\}$, and set $Z_s(z) = Y_s(z) - Y_a(z)$ for $a \le s \le b'$. For $z \in D_a^*$ and almost every $s \in (a, b')$, we have
\[
\partial_s Z_s(z)
= \one_{D_s^*}(z) \int_{\{x \in \T : y \in I_s(x)\}} X(S_s(x), z)\,\frac{dx}{2\rho_s},
\]
and hence $|\partial_s Z_s(z)| \le B$ and $|Z_s(z)| \le B(b' - a)$. Fix $v \in [-1, 1]$ and define
\[
F(s) = \int_{D_a^*} \exp\bigl(v Z_s(z)\bigr)\,d\mu(z), \qquad a \le s \le b'.
\]
Then $F(a) = \mu(D_a^*)$. Because $\mu$ is finite, $\mu(\{z \in \D : T(z) = s\}) = 0$ for all but at most countably many $s \in (a, b')$. For every such $s$, the condition $z \in D_s^*$ with $y \in I_s(x)$ agrees $\mu$-almost everywhere with $z \in S_s(x)$. Differentiating under the integral sign and applying Fubini's theorem gives, for almost every $s \in (a, b')$,
\[
F'(s) = v \int_{\T} \left(\int_{S_s(x)} \exp\bigl(v Z_s(z)\bigr) X(S_s(x), z)\,d\mu(z)\right) \frac{dx}{2\rho_s}.
\]

For each box $S = S_s(x)$, fix the point $w_S = (1 - h_s / 2) e(x) \in S$. Because $\int_S X(S, z)\,d\mu(z) = 0$ and $\exp(v Z_s(w_S))$ does not depend on $z$, we have
\[
\int_S \exp\bigl(v Z_s(z)\bigr) X(S, z)\,d\mu(z)
= \int_S \Bigl(\exp\bigl(v Z_s(z)\bigr) - \exp\bigl(v Z_s(w_S)\bigr)\Bigr) X(S, z)\,d\mu(z).
\]
By \eqref{eq:osc-cond} and $|v| \le 1$, we have $|v(Z_s(w_S) - Z_s(z))| \le |v| B \le B$ for all $z \in S$. Using the  inequality $|1 - e^t| = |\int_0^t e^\xi\,d\xi| \le |t| e^{|t|} \le |t| e^B$ (for $|t| \le B$), we obtain
\begin{align*}
\Bigl|\exp\bigl(v Z_s(z)\bigr) - \exp\bigl(v Z_s(w_S)\bigr)\Bigr|
&= \exp\bigl(v Z_s(z)\bigr) \Bigl|1 - \exp\bigl(v(Z_s(w_S) - Z_s(z))\bigr)\Bigr| \\
&\le B e^B |v| \exp\bigl(v Z_s(z)\bigr).
\end{align*}
Using $|X(S, z)| \le B$, integrating back over $x \in \T$ ), and using $D_s^* \subseteq D_a^*$, we get
\[
F'(s)
\le B^2 e^B v^2 \int_{D_s^*} \exp\bigl(v Z_s(z)\bigr)\,d\mu(z)
\le C_B v^2 F(s)
\]
for almost every $s \in (a, b')$, where $C_B = B^2 e^B$. Hence $\frac{d}{ds}\bigl(e^{-C_B v^2 (s - a)} F(s)\bigr) \le 0$ almost everywhere on $(a, b')$, which gives
\[
\int_{D_a^*} \exp\bigl(v(Y_{b'}(z) - Y_a(z))\bigr)\,d\mu(z)
= F(b')
\le \exp\bigl(C_B v^2 (b' - a)\bigr) \mu(D_a^*).
\]

Now let $u > 0$. If $u \ge B(b' - a)$, then $|Y_{b'}(z) - Y_a(z)| \le B(b' - a) \le u$ for all $z \in \D$, so $D_{Y_{b'} - Y_a}(u) = 0$. If $0 < u < B(b' - a)$, set $v = u / (2 C_B (b' - a))$. Since $B \ge 1$, we have $C_B = B^2 e^B \ge e B$, so $0 < v < 1 / (2e) < 1$. Because $Y_{b'} - Y_a = 0$ outside $D_a^*$, Markov's inequality gives
\begin{align*}
\mu\bigl(\{z \in \D : Y_{b'}(z) - Y_a(z) > u\}\bigr)
&\le e^{-v u} \int_{D_a^*} \exp\bigl(v(Y_{b'}(z) - Y_a(z))\bigr)\,d\mu(z) \\
&\le \exp\bigl(C_B v^2 (b' - a) - v u\bigr) \mu(D_a^*) \\
&= \exp\left(-\frac{u^2}{4 C_B (b' - a)}\right) \mu(D_a^*).
\end{align*}
Applying the same argument with $-v$ in place of $v$ bounds $\mu(\{Y_{b'} - Y_a < -u\})$ by the same right-hand side. Adding the two bounds gives
\begin{equation}\label{eq:inc-subgauss}
D_{Y_{b'} - Y_a}(u)
\le 2 \exp\left(-\frac{u^2}{4 C_B (b' - a)}\right) \mu(D_a^*), \qquad u > 0.
\end{equation}

For each integer $j \ge 0$, take $[a, b') = N_j = [2^j - 1, 2^{j+1} - 1)$ of length $M = 2^j$, and define
\[
R_j(z) = \sup_{a \le s \le b'} |Y_s(z) - Y_a(z)|.
\]
Then $R_j(z) = 0$ outside $D_a^* \subseteq E_j$. For each integer $\ell \ge 0$, divide $[a, b')$ into $2^\ell$ equal subintervals $[a_{\ell, k}, b_{\ell, k})$ ($0 \le k < 2^\ell$) of length $M 2^{-\ell}$, where $a_{\ell, k} = a + k M 2^{-\ell}$ and $b_{\ell, k} = a + (k + 1) M 2^{-\ell}$. By continuity of $s \mapsto Y_s(z)$, every dyadic point $s \in [a, b']$ can be reached from $a$ by summing at most one increment $Y_{b_{\ell, k}}(z) - Y_{a_{\ell, k}}(z)$ at each level $\ell \ge 0$, so
\[
R_j(z) \le \sum_{\ell = 0}^{\infty} \max_{0 \le k < 2^\ell} \bigl|Y_{b_{\ell, k}}(z) - Y_{a_{\ell, k}}(z)\bigr|.
\]
Given $u \ge \sqrt{M}$, set $u_\ell = (1 - 2^{-1/4}) u\,2^{-\ell / 4}$ for $\ell \ge 0$, so that $\sum_{\ell = 0}^{\infty} u_\ell = u$. By the union bound, \eqref{eq:inc-subgauss}, and $\mu(D_{a_{\ell, k}}^*) \le \mu(D_a^*) \le \mu(E_j)$, we obtain
\begin{align*}
D_{R_j}(u)
&\le \sum_{\ell = 0}^{\infty} \sum_{k = 0}^{2^\ell - 1} D_{Y_{b_{\ell, k}} - Y_{a_{\ell, k}}}(u_\ell) \\
&\le 2 \mu(E_j) \sum_{\ell = 0}^{\infty} 2^\ell \exp\left(-\alpha \frac{u^2}{M} 2^{\ell / 2}\right),
\end{align*}
where $\alpha = (1 - 2^{-1/4})^2 / (4 C_B)$. Because $u^2 / M \ge 1$ and $2^{\ell / 2} \ge \frac{1}{2} + \frac{1}{2} 2^{\ell / 2}$ for all $\ell \ge 0$, setting $c_1 = \alpha / 2$ gives $\alpha (u^2 / M) 2^{\ell / 2} \ge c_1 (u^2 / M) + c_1 2^{\ell / 2}$, and therefore
\[
D_{R_j}(u)
\le 2 \mu(E_j) \exp\left(-c_1 \frac{u^2}{M}\right) \sum_{\ell = 0}^{\infty} 2^\ell \exp\left(-c_1 2^{\ell / 2}\right)
= C_1 \exp\left(-c_1 \frac{u^2}{M}\right) \mu(E_j).
\]
For $0 < u < \sqrt{M}$, we have $u^2 / M < 1$, so $$D_{R_j}(u) \le \mu(E_j) \le e^{c_1} \exp(-c_1 u^2 / M) \mu(E_j).$$

Finally, for any $v \ge 0$, choose $J \ge 0$ such that $v \in N_J = [2^J - 1, 2^{J+1} - 1)$. Since $Y_0(z) = 0$, writing
\[
Y_v(z)
= \sum_{j = 0}^{J - 1} \bigl(Y_{2^{j+1} - 1}(z) - Y_{2^j - 1}(z)\bigr)
+ \bigl(Y_v(z) - Y_{2^J - 1}(z)\bigr)
\]
shows that $$|Y_v(z)| \le \sum_{j = 0}^{J} R_j(z) \le \sum_{j = 0}^{\infty} R_j(z).$$ Taking the supremum over $v \ge 0$ gives $\sup_{v \ge 0} |Y_v| \le \sum_{j = 0}^{\infty} R_j$, and Lemma~\ref{lem:dyadic-blocks} completes the proof.
\end{proof}

\begin{lemma}\label{lem:osc-check}
Let $K \in \{k, k^\pm\}$, and let $a(S)$ and $d(S)$ be bounded Borel functions on the box parameter space with $\|a\|_\infty + \|d\|_\infty \le M_0$. Then $X(S, z) = a(S) K_S(z) + d(S)$ and its real part both satisfy \eqref{eq:osc-cond} with a constant $B$ depending only on $M_0$.
\end{lemma}

\begin{proof}
Fix $0 \le a_0 \le s$, $x \in \T$, and two points $z = r e^{2\pi i y}$ and $z' = r' e^{2\pi i y'}$ in $S_s(x)$. By the definition of $S_s(x)$, we have $1 - r \le h_s$ and $1 - r' \le h_s$, so $T(z) \ge s$ and $T(z') \ge s$. In particular, for every $\tau \in [a_0, s)$ we have $1 - r \le h_s < h_\tau$ and $1 - r' \le h_s < h_\tau$, so membership of $z$ and $z'$ in $S_\tau(\xi)$ depends only on their angles $y$ and $y'$.

Since $y, y' \in I_s(x) = [x - \rho_s, x + \rho_s)$, we have $\dist_{\T}(y, y') \le 2\rho_s = h_s / 16$ and $|r - r'| \le h_s$. Using $|e^{2\pi i y} - e^{2\pi i y'}| \le 2\pi \dist_{\T}(y, y')$, we obtain
\begin{align*}
|z - z'|
&\le |r - r'| + r' |e^{2\pi i y} - e^{2\pi i y'}| \\
&\le h_s + 2\pi (2\rho_s)
= \left(1 + \frac{\pi}{8}\right) h_s \le 2 h_s.
\end{align*}

For each $\tau \in [a_0, s)$, set
\[
A_\tau(y) = \{\xi \in \T : y \in I_\tau(\xi)\} = (y - \rho_\tau, y + \rho_\tau],
\qquad
A_\tau(y') = \{\xi \in \T : y' \in I_\tau(\xi)\} = (y' - \rho_\tau, y' + \rho_\tau].
\]
Both $A_\tau(y)$ and $A_\tau(y')$ are arcs of length $2\rho_\tau \le 1/16$, centered at $y$ and $y'$, respectively. Put
\[
E_\tau(y, y') = \bigl(A_\tau(y) \setminus A_\tau(y')\bigr) \cup \bigl(A_\tau(y') \setminus A_\tau(y)\bigr).
\]
Since $\dist_{\T}(y, y') \le 2\rho_s < 2\rho_\tau$, each of the two set differences $A_\tau(y) \setminus A_\tau(y')$ and $A_\tau(y') \setminus A_\tau(y)$ is an arc of length $\dist_{\T}(y, y')$, so
\[
|E_\tau(y, y')| = 2\, \dist_{\T}(y, y') \le 4\rho_s.
\]
Note also that $|K_S(w)| \le C_0$ on $S$ for an absolute constant $C_0$, and hence
\[
|X(S, w)| \le |a(S)| |K_S(w)| + |d(S)| \le (C_0 + 1) M_0 =: C_1 M_0.
\]

Because $T(z) \ge s$ and $T(z') \ge s$, we can write
\[
Y_s(z) - Y_{a_0}(z) = \int_{a_0}^{s} \int_{A_\tau(y)} X\bigl(S_\tau(\xi), z\bigr)\,\frac{d\xi}{2\rho_\tau}\,d\tau,
\]
and the same formula holds for $z'$ with $A_\tau(y')$ in place of $A_\tau(y)$. Splitting the $\xi$-integral at each scale $\tau \in [a_0, s)$ into $A_\tau(y) \setminus A_\tau(y')$, $A_\tau(y') \setminus A_\tau(y)$, and $A_\tau(y) \cap A_\tau(y')$, we get
\begin{align*}
&\bigl|\bigl(Y_s(z) - Y_{a_0}(z)\bigr) - \bigl(Y_s(z') - Y_{a_0}(z')\bigr)\bigr| \\
 \le& \int_{a_0}^{s} \left(\int_{A_\tau(y) \setminus A_\tau(y')} |X(S_\tau(\xi), z)|\,\frac{d\xi}{2\rho_\tau}
+ \int_{A_\tau(y') \setminus A_\tau(y)} |X(S_\tau(\xi), z')|\,\frac{d\xi}{2\rho_\tau}\right) d\tau \\
& + \int_{a_0}^{s} \int_{A_\tau(y) \cap A_\tau(y')} \bigl|X\bigl(S_\tau(\xi), z\bigr) - X\bigl(S_\tau(\xi), z'\bigr)\bigr|\,\frac{d\xi}{2\rho_\tau}\,d\tau.
\end{align*}
Using $|X(S, w)| \le C_1 M_0$ in the first term, and noting that $d(S_\tau(\xi))$ cancels in the second term while $|a(S_\tau(\xi))| \le M_0$, we find
\begin{align*}
&\bigl|\bigl(Y_s(z) - Y_{a_0}(z)\bigr) - \bigl(Y_s(z') - Y_{a_0}(z')\bigr)\bigr| \\
  \le& C_1 M_0 \int_{a_0}^{s} \frac{|E_\tau(y, y')|}{2\rho_\tau}\,d\tau
+ M_0 \int_{a_0}^{s} \int_{A_\tau(y) \cap A_\tau(y')} \bigl|K_{S_\tau(\xi)}(z) - K_{S_\tau(\xi)}(z')\bigr|\,\frac{d\xi}{2\rho_\tau}\,d\tau.
\end{align*}

Since $\rho_s / \rho_\tau = 2^{\tau - s}$ and $|E_\tau(y, y')| \le 4\rho_s$, the first integral is bounded by
\[
C_1 M_0 \int_{a_0}^{s} \frac{4\rho_s}{2\rho_\tau}\,d\tau
= 2 C_1 M_0 \int_{a_0}^{s} 2^{\tau - s}\,d\tau
= 2 C_1 M_0\,\frac{1 - 2^{a_0 - s}}{\log 2}
\le \frac{2 C_1 M_0}{\log 2}.
\]

In the second integral, the term $L_\tau^{-1}$ cancels for both choices of $K$. When $K = k$, we have
\[
\bigl|k_{S_\tau(\xi)}(z) - k_{S_\tau(\xi)}(z')\bigr|
= \left|\frac{e^{-2\pi i \xi}(z' - z)}{h_\tau}\right|
= \frac{|z - z'|}{h_\tau}
\le \frac{2 h_s}{h_\tau}
= 2 \cdot 2^{\tau - s}.
\]
Since $|A_\tau(y) \cap A_\tau(y')| \le |A_\tau(y)| = 2\rho_\tau$, it follows that
\[
\int_{A_\tau(y) \cap A_\tau(y')} \bigl|k_{S_\tau(\xi)}(z) - k_{S_\tau(\xi)}(z')\bigr|\,\frac{d\xi}{2\rho_\tau}
\le 2 \cdot 2^{\tau - s}.
\]
When $K = k^\pm$, we have
\[
\bigl|k_{S_\tau(\xi)}^\pm(z) - k_{S_\tau(\xi)}^\pm(z')\bigr|
= \bigl|\bigl(\chi_{S_-}(z) - \chi_{S_+}(z)\bigr) - \bigl(\chi_{S_-}(z') - \chi_{S_+}(z')\bigr)\bigr|.
\]
For $\xi \in A_\tau(y) \cap A_\tau(y')$, the points $z$ and $z'$ fall into opposite halves of $S_\tau(\xi)$ if and only if $\xi$ lies in the shorter arc between $y$ and $y'$, which has length $\dist_{\T}(y, y') \le 2\rho_s$. On that arc the difference is $2$, and elsewhere it is $0$. Therefore,
\[
\int_{A_\tau(y) \cap A_\tau(y')} \bigl|k_{S_\tau(\xi)}^\pm(z) - k_{S_\tau(\xi)}^\pm(z')\bigr|\,\frac{d\xi}{2\rho_\tau}
\le \frac{2 \cdot 2\rho_s}{2\rho_\tau}
= 2 \cdot 2^{\tau - s}.
\]
In both cases, integrating over $\tau \in [a_0, s)$ gives
\[
M_0 \int_{a_0}^{s} 2 \cdot 2^{\tau - s}\,d\tau
= 2 M_0\,\frac{1 - 2^{a_0 - s}}{\log 2}
\le \frac{2 M_0}{\log 2}.
\]

Adding the two bounds shows that $X$ satisfies \eqref{eq:osc-cond} with $B = 2(C_1 + 1) M_0 / \log 2$. Since the measure $d\xi\,d\tau / (2\rho_\tau)$ is real and positive, taking the real part commutes with the integral, so $\RePart X$ also satisfies \eqref{eq:osc-cond} with the same constant $B$.
\end{proof}

\begin{lemma}\label{lem:lacunary}
Let $0 < p < \infty$ and let $\mu$ be a finite positive Borel measure on $\D$. For independent symmetric $\pm 1$-valued random variables $\{\varepsilon_n\}_{n \ge -1}$, the random holomorphic function
\[
P_\varepsilon(z) = \varepsilon_{-1} + \sum_{n=0}^{\infty} \varepsilon_n z^{2^n}
\]
satisfies $\|P_\varepsilon\|_{\B} \le C_0$ uniformly and $\Prob\{|P_\varepsilon(z)| > c_0 L(z)\} \ge c_0$ for all $z \in \D$, where $C_0, c_0 > 0$ are absolute constants. Hence
\begin{equation}\label{eq:radial-lower}
\int_{\D} L(z)^p\,d\mu(z) \lesssim \|J_\mu\|_{\B \to L^p(\mu)}^p.
\end{equation}
\end{lemma}

\begin{proof}
Write $r = |z|$. Since $|\varepsilon_n z^{2^n}| = r^{2^n}$ converges uniformly on every compact subset of $\D$, each $P_\varepsilon$ is holomorphic on $\D$, and we may differentiate term by term to obtain
\[
P_\varepsilon'(z) = \varepsilon_0 + \sum_{n=1}^{\infty} \varepsilon_n 2^n z^{2^n - 1}.
\]
First, $|P_\varepsilon(0)| = |\varepsilon_{-1}| = 1$. If $r \le 1/2$, we use $2^n \ge 2n$ for $n \ge 1$ (so $2^n - 1 - n \ge n - 1$) to get
\begin{align*}
|P_\varepsilon'(z)|
&\le 1 + \sum_{n=1}^{\infty} 2^n r^{2^n - 1}
\le 1 + \sum_{n=1}^{\infty} 2^n 2^{-(2^n - 1)} \\
&= 1 + \sum_{n=1}^{\infty} 2^{n + 1 - 2^n}
\le 1 + \sum_{n=1}^{\infty} 2^{-(n - 1)} = 3.
\end{align*}
If $r > 1/2$, then $(1 - r)^{-1} > 2$, so there is a unique integer $N \ge 1$ such that
\[
2^N \le \frac{1}{1 - r} < 2^{N+1}.
\]
In particular, $2^N(1 - r) \le 1$ and $2^{N+1}(1 - r) > 1$. Using $r = 1 - (1 - r) \le e^{-(1 - r)}$ and $r^{-1} < 2$, we split the sum at $n = N$. For $0 \le n \le N$, we have $r^{2^n - 1} \le 1$. For $n = N + k$ with $k \ge 1$, we have
\[
r^{2^{N+k} - 1}
= r^{-1} r^{2^{N+k}}
\le 2 \exp\bigl(-2^{N+k}(1 - r)\bigr)
\le 2 \exp\bigl(-2^{k-1}\bigr),
\]
because $2^{N+k}(1 - r) = 2^{k-1} \cdot 2^{N+1}(1 - r) > 2^{k-1}$. Therefore,
\begin{align*}
|P_\varepsilon'(z)|
&\le \sum_{n=0}^{N} 2^n + 2 \sum_{k=1}^{\infty} 2^{N+k} \exp\bigl(-2^{k-1}\bigr) \\
&\le 2^{N+1} + 2 \cdot 2^N \sum_{k=1}^{\infty} 2^k \exp\bigl(-2^{k-1}\bigr)
\le C_1 2^N
\le \frac{C_1}{1 - r},
\end{align*}
where $C_1 = 2 + 2 \sum_{k=1}^{\infty} 2^k \exp(-2^{k-1}) < \infty$. Since $1 - |z|^2 = (1 + r)(1 - r) \le 2(1 - r)$ and $2 C_1 > 3$, we have $(1 - |z|^2)|P_\varepsilon'(z)| \le 2 C_1$ for all $z \in \D$. Thus $\|P_\varepsilon\|_{\B} \le 1 + 2 C_1 =: C_0$ uniformly in $\varepsilon$.

Next, we estimate $\E[|P_\varepsilon(z)|^2]$. For each fixed $z \in \D$, the series $\sum_{n=0}^{\infty} r^{2^n}$ converges, so we may expand $|P_\varepsilon(z)|^2 = P_\varepsilon(z)\overline{P_\varepsilon(z)}$ and take expectations term by term. By independence and $\E[\varepsilon_m \varepsilon_n] = \delta_{mn}$, all off-diagonal terms vanish and we get
\[
\E\bigl[|P_\varepsilon(z)|^2\bigr] = 1 + \sum_{n=0}^{\infty} r^{2^{n+1}}.
\]
If $r \le 1/2$, then $2^{n+1} \ge 2(n + 1)$ gives $r^{2^{n+1}} \le 4^{-(n+1)}$, so
\[
1 \le \E\bigl[|P_\varepsilon(z)|^2\bigr] \le 1 + \sum_{n=0}^{\infty} 4^{-(n+1)} = \frac{4}{3} \le 2,
\]
while $1 \le (1 - r)^{-1} \le 2$ implies $L(z)^2 = 1 + \log_2(1/(1 - r)) \in [1, 2]$.

If $r > 1/2$, let $N \ge 1$ be as above, so that
\[
N + 1 \le 1 + \log_2 \frac{1}{1 - r} = L(z)^2 < N + 2.
\]
Note that $g(x) = 1 - x - e^{-2x}$ satisfies $g''(x) = -4e^{-2x} < 0$, $g(0) = 0$, and $g(1/2) = 1/2 - e^{-1} > 0$, so $g(x) \ge 0$ on $[0, 1/2]$. Taking $x = 1 - r \in (0, 1/2)$ gives $r \ge e^{-2(1 - r)}$. For every $0 \le n \le N$, we have $2^{n+1}(1 - r) \le 2^{N+1}(1 - r) \le 2$, and hence
\[
r^{2^{n+1}} \ge \exp\bigl(-2 \cdot 2^{n+1}(1 - r)\bigr) \ge e^{-4}.
\]
For $n > N$, we use $r \le e^{-(1 - r)}$ and $2^{N+1}(1 - r) > 1$ to get
\[
r^{2^{n+1}}
\le \exp\bigl(-2^{n+1}(1 - r)\bigr)
= \exp\bigl(-2^{n - N} \cdot 2^{N+1}(1 - r)\bigr)
\le \exp\bigl(-2^{n - N}\bigr).
\]
Summing over $0 \le n \le N$ and $n > N$ gives
\[
1 + e^{-4}(N + 1)
\le \E\bigl[|P_\varepsilon(z)|^2\bigr]
\le 1 + (N + 1) + C_2,
\]
where $C_2 = \sum_{k=1}^{\infty} \exp(-2^k) < \infty$. Since $1 + e^{-4}(N + 1) > e^{-4}(N + 2) > e^{-4} L(z)^2$ (and $1 \ge \frac{1}{2} L(z)^2 > e^{-4} L(z)^2$ for $r \le 1/2$), we obtain
\[
c_1 L(z)^2 \le \E\bigl[|P_\varepsilon(z)|^2\bigr] \le (2 + C_2) L(z)^2
\]
for all $z \in \D$, with $c_1 = e^{-4}$.

Now set $u_{-1} = 1$, $u_n = z^{2^n}$ for $n \ge 0$, and $a_n = |u_n|^2$, so that $a_{-1} = 1$ and $a_n = r^{2^{n+1}}$ for $n \ge 0$. Expanding $|P_\varepsilon(z)|^4 = P_\varepsilon(z)^2 \overline{P_\varepsilon(z)}^2$ and taking expectations term by term gives
\[
\E\bigl[|P_\varepsilon(z)|^4\bigr]
= \sum_{a, b, c, d \ge -1} \E[\varepsilon_a \varepsilon_b \varepsilon_c \varepsilon_d]\, u_a u_b \bar{u}_c \bar{u}_d.
\]
By independence and symmetry, $\E[\varepsilon_a \varepsilon_b \varepsilon_c \varepsilon_d] = 0$ unless the four indices pair up, in which case the expectation is $1$. If $a = b = c = d = n$, the term is $|u_n|^4 = a_n^2$. For each pair of distinct indices $m < n$, there are $\binom{4}{2} = 6$ ways to place two $m$'s and two $n$'s among $(a, b, c, d)$: four choices give $u_m u_n \bar{u}_m \bar{u}_n = a_m a_n$, one gives $u_m^2 \bar{u}_n^2$, and one gives $u_n^2 \bar{u}_m^2$. Since $|u_m^2 \bar{u}_n^2| = |u_n^2 \bar{u}_m^2| = a_m a_n$, the sum of these six terms is at most $6 a_m a_n$. Hence
\begin{align*}
\E\bigl[|P_\varepsilon(z)|^4\bigr]
&\le \sum_{n \ge -1} a_n^2 + 6 \sum_{-1 \le m < n} a_m a_n \\
&\le 3 \sum_{n \ge -1} a_n^2 + 6 \sum_{-1 \le m < n} a_m a_n \\
&= 3 \left(\sum_{n \ge -1} a_n\right)^2
= 3 \Bigl(\E\bigl[|P_\varepsilon(z)|^2\bigr]\Bigr)^2.
\end{align*}

Set $W = |P_\varepsilon(z)|^2 \ge 0$. Splitting $W$ at $\frac{1}{2}\E[W]$ and using the Cauchy--Schwarz inequality, we have
\begin{align*}
\E[W]
&\le \frac{1}{2}\E[W] + \E\bigl[W \chi_{\{W > \frac{1}{2}\E[W]\}}\bigr] \\
&\le \frac{1}{2}\E[W] + \bigl(\E[W^2]\bigr)^{1/2} \Bigl(\Prob\bigl\{W > \tfrac{1}{2}\E[W]\bigr\}\Bigr)^{1/2}.
\end{align*}
Subtracting $\frac{1}{2}\E[W]$ and squaring both sides yields the Paley--Zygmund estimate
\[
\Prob\left\{|P_\varepsilon(z)|^2 > \frac{1}{2} \E\bigl[|P_\varepsilon(z)|^2\bigr]\right\}
\ge \frac{1}{4}\,\frac{\bigl(\E[W]\bigr)^2}{\E[W^2]}
\ge \frac{1}{12}.
\]
Because $\E[|P_\varepsilon(z)|^2] \ge c_1 L(z)^2$, setting $c_0 = \min(\sqrt{c_1 / 2}, 1/12)$ gives
\[
\Prob\bigl\{|P_\varepsilon(z)| > c_0 L(z)\bigr\}
\ge \Prob\left\{|P_\varepsilon(z)|^2 > \frac{1}{2}\E\bigl[|P_\varepsilon(z)|^2\bigr]\right\}
\ge \frac{1}{12} \ge c_0
\]
for every $z \in \D$. Finally, for each fixed $z \in \D$ we have $$|P_\varepsilon(z)|^p \ge (c_0 L(z))^p \chi_{\{|P_\varepsilon(z)| > c_0 L(z)\}}.$$ Taking expectations, integrating over $\D$ with respect to $\mu$, and applying Tonelli's theorem gives
\begin{align*}
c_0^{p+1} \int_{\D} L(z)^p\,d\mu(z)
&\le \int_{\D} \bigl(c_0 L(z)\bigr)^p \Prob\bigl\{|P_\varepsilon(z)| > c_0 L(z)\bigr\}\,d\mu(z) \\
&\le \int_{\D} \E\bigl[|P_\varepsilon(z)|^p\bigr]\,d\mu(z) \\
&= \E\left[\int_{\D} |P_\varepsilon(z)|^p\,d\mu(z)\right] \\
&\le \E\Bigl[\|J_\mu\|_{\B \to L^p(\mu)}^p \|P_\varepsilon\|_{\B}^p\Bigr]\\
&\le C_0^p \|J_\mu\|_{\B \to L^p(\mu)}^p.
\end{align*}
Dividing by $c_0^{p+1}$ proves \eqref{eq:radial-lower}.
\end{proof}

We now prove the centered Bergman-kernel lemma required for the Bergman-phase characterization in Theorem~\ref{thm:bloch}(v) and Corollary~\ref{cor:bloch-p1}. Let $K(z, w) = (1 - z\bar w)^{-2}$. For a nonzero finite positive Borel measure $\mu$ on $\D$, set
\[
A_\mu(w) = \int_{\D} |K(z, w)|\,d\mu(z) > 0,
\qquad
R(z, w) = K(z, w) - |K(z, w)| \frac{\overline{P\mu(w)}}{A_\mu(w)},
\qquad z, w \in \D.
\]
Since $\overline{(1 - w\bar z)^2} = (1 - z\bar w)^2$, we have $\int_{\D} K(z, w)\,d\mu(z) = \overline{P\mu(w)}$, and therefore
\begin{equation}\label{eq:R-centered}
\int_{\D} R(z, w)\,d\mu(z) = \overline{P\mu(w)} - A_\mu(w) \frac{\overline{P\mu(w)}}{A_\mu(w)} = 0 \qquad (w \in \D).
\end{equation}

\begin{lemma}\label{lem:bergman-centered}
Let $0 < p < \infty$ and let $\mu$ be a nonzero finite positive Borel measure on $\D$.
\begin{enumerate}
\item[(i)] The Bergman projection $P : L^\infty(\D) \to \B$ is bounded and surjective: $\|P(b)\|_{\B} \le C_0 \|b\|_\infty$ for every $b \in L^\infty(\D)$, and for every $f \in \B$ the function
\begin{equation}\label{eq:bf-rep}
b_f(w) = (1 - |w|^2)\bigl(2 f(w) + w f'(w)\bigr), \qquad w \in \D,
\end{equation}
satisfies $\|b_f\|_\infty \le C_0 \|f\|_{\B}$ and $P(b_f) = f$ on $\D$.
\item[(ii)] For every Borel function $b$ on $\D$ with $\|b\|_\infty \le 1$,
\begin{equation}\label{eq:R-Lp}
\int_{\D} \left|\int_{\D} b(w) R(z, w)\,dA(w)\right|^p d\mu(z) \lesssim \int_{\D} L(z)^p\,d\mu(z).
\end{equation}
Also, if $\int_{\D} L(z)^p\,d\mu(z) < \infty$ and $b$ is supported on $\{w \in \D : 1 - |w| < e^{-N}\}$ with $\|b\|_\infty \le 1$, then the left-hand side of \eqref{eq:R-Lp} tends to $0$ as $N \to \infty$, uniformly in $b$.
\end{enumerate}
\end{lemma}

\begin{proof}
We first note the standard angular integral estimate: for every $\alpha > 1$ and $0 \le \rho < 1$,
\begin{equation}\label{eq:ang-int}
\int_{\T} |1 - \rho \xi|^{-\alpha}\,dm(\xi) \lesssim (1 - \rho)^{1 - \alpha},
\end{equation}
where $dm$ denotes normalized arc length on $\T$. Indeed, writing $\xi = e^{i\theta}$ with $\theta \in [-\pi, \pi]$, we have $|1 - \rho e^{i\theta}| \asymp 1 - \rho + |\theta|$, and integrating $(1 - \rho + |\theta|)^{-\alpha}$ over $[-\pi, \pi]$ gives \eqref{eq:ang-int}.

For (i), if $b \in L^\infty(\D)$, then $|P(b)(0)| \le \|b\|_\infty$ and differentiating under the integral sign gives
\[
|(P b)'(z)|
= \left|2 \int_{\D} \frac{\bar w b(w)}{(1 - z\bar w)^3}\,dA(w)\right|
\le 2 \|b\|_\infty \int_0^1 \left(\int_{\T} |1 - |z|\rho \xi|^{-3}\,dm(\xi)\right) 2\rho\,d\rho.
\]
By \eqref{eq:ang-int} with $\alpha = 3$, the inner integral is $\lesssim (1 - |z|\rho)^{-2}$, and hence
\[
\int_0^1 (1 - |z|\rho)^{-2}\, 2\rho\, d\rho
\le 2 \int_0^1 (1 - |z|\rho)^{-2}\, d\rho
= 2\left[\frac{\rho}{1 - |z|\rho}\right]_0^1
= \frac{2}{1 - |z|}
\le \frac{4}{1 - |z|^2}.
\]
 Thus $\|P(b)\|_{\B} \le C_0 \|b\|_\infty$. 
 
 Conversely, given $f(z) = \sum_{n=0}^{\infty} a_n z^n \in \B$, we see that $(1 - |w|^2)|f(w)| \lesssim \|f\|_{\B}$ and $(1 - |w|^2)|w f'(w)| \le \|f\|_{\B}$ for all $w \in \D$. Hence $b_f$ in \eqref{eq:bf-rep} satisfies $\|b_f\|_\infty \le C_0 \|f\|_{\B}$. Using $K(z, w) = \sum_{n=0}^{\infty} (n + 1) z^n \bar w^n$ and $2 f(w) + w f'(w) = \sum_{n=0}^{\infty} (n + 2) a_n w^n$, orthogonality on circles gives for each $n \ge 0$:
\begin{align*}
(n + 1)(n + 2) a_n \int_{\D} (1 - |w|^2) |w|^{2n}\,dA(w)
&= (n + 1)(n + 2) a_n \int_0^1 (1 - x) x^n\,dx \\
&= (n + 1)(n + 2) a_n \left(\frac{1}{n + 1} - \frac{1}{n + 2}\right) = a_n,
\end{align*}
where we substituted $x = |w|^2$ ($dA(w) = dx\,dm(\xi)$). Summing over $n \ge 0$ gives $P(b_f) = f$ on $\D$.

For (ii), write $d(z) = 1 - |z|$, $\Lambda(z) = \log(e / d(z))$, and $T_e(z) = \Lambda(z) - 1 = \log(1 / d(z))$. Note that $\Lambda(z) \asymp L(z)^2$ uniformly on $\D$, so $$\Lambda(z)^{p/2} \asymp L(z)^p.$$ 
 For any Borel function $b$ with $\|b\|_\infty \le 1$ and any $s \ge 0$, define
\[
Z_s(z) = \int_{|w| \le 1 - e^{-s}} b(w) R(z, w)\,dA(w), \qquad z \in \D.
\]
For each fixed $z \in \D$, we have $|R(z, w)| \le 2 |K(z, w)| \le 2 d(z)^{-2}$, so the limit $Z_\infty(z) = \int_{\D} b(w) R(z, w)\,dA(w)$ converges absolutely. Writing $w = (1 - h)\xi$ on $\{|w| = 1 - e^{-s}\}$ with $h = e^{-s}$ and $\xi \in \T$, we have $dA(w) = 2 h (1 - h)\,dm(\xi)\,ds$. Because $|R(z, w)| \le 2 |1 - z\bar w|^{-2}$ and $|\nabla_z R(z, w)| \lesssim |1 - z\bar w|^{-3}$, applying \eqref{eq:ang-int} with $\alpha = 2$ and $\alpha = 3$ (and noting $1 - |z|(1 - h) \asymp h + d(z)$) gives, for almost every $s \ge 0$,
\begin{equation}\label{eq:Zs-deriv}
|\partial_s Z_s(z)| \lesssim \frac{h}{h + d(z)} \lesssim e^{-(s - T_e(z))_+},
\qquad
|\nabla_z \partial_s Z_s(z)| \lesssim \frac{h}{(h + d(z))^2} \le h^{-1},
\end{equation}
where $x_+ = \max(x, 0)$.

Fix an exponent $r > \max(2, p)$, let $0 \le a \le s$, set $Y_s(z) = Z_s(z) - Z_a(z)$, and write $h = e^{-s}$. For any $z, w \in \D$, observe that $$|1 - z\bar w|^2 - |z - w|^2 = (1 - |z|^2)(1 - |w|^2) > 0,$$ 
  so $|z - w| \le |1 - z\bar w| =: D$. Integrating the smaller of the two bounds $$|\partial_u Z_u(z) - \partial_u Z_u(w)| \lesssim \min(1, e^u |z - w|)$$ from \eqref{eq:Zs-deriv} over $u \in [a, s]$ (splitting at $u_* = \log(1 / |z - w|)$ when $a < u_* < s$) gives
\begin{equation}\label{eq:Ys-diff}
|Y_s(z) - Y_s(w)|
\lesssim \int_a^s \min\bigl(1,\, e^u |z - w|\bigr)\,du
\lesssim \log\left(e + \frac{|z - w|}{h}\right)
\le \log\left(e + \frac{D}{h}\right).
\end{equation}

Set $E(s) = \int_{\D} |Y_s(z)|^r\,d\mu(z)$ for $s \ge a$. On bounded $s$-intervals, $Y_s$ and $\partial_s Y_s$ are uniformly bounded by \eqref{eq:Zs-deriv}, so $E$ is absolutely continuous and we may differentiate under the integral sign and apply Fubini's theorem. Since $r > 2$, we have $\partial_s |Y_s|^r = r \RePart(|Y_s|^{r-2}\overline{Y_s}\,\partial_s Y_s)$. Subtracting $|Y_s(w)|^{r-2}\overline{Y_s(w)}$ from $|Y_s(z)|^{r-2}\overline{Y_s(z)}$ inside the $z$-integral leaves the value unchanged because $\int_{\D} R(z, w)\,d\mu(z) = 0$ by \eqref{eq:R-centered}. Hence, with $w = (1 - h)\xi$,
\[
E'(s) = r \int_{\T} \int_{\D} \RePart\Bigl[\bigl(|Y_s(z)|^{r-2}\overline{Y_s(z)} - |Y_s(w)|^{r-2}\overline{Y_s(w)}\bigr) b(w) R(z, w)\Bigr]\,d\mu(z)\,2h(1 - h)\,dm(\xi).
\]
For $r > 2$ and any $u, v \in \C$, the mean value theorem gives
   $$\bigl||u|^{r-2}\bar u - |v|^{r-2}\bar v\bigr| \le C_r (|u| + |u - v|)^{r-2} |u - v|.$$ Applying this together with \eqref{eq:Ys-diff} gives
\[
\bigl||Y_s(z)|^{r-2}\overline{Y_s(z)} - |Y_s(w)|^{r-2}\overline{Y_s(w)}\bigr|
\le C_r \bigl(1 + |Y_s(z)|\bigr)^{r-2} \log^{r-1}\!\left(e + \frac{D}{h}\right).
\]
Since $D = |1 - z\bar w| \ge 1 - |w| = h$ and $\log^{r-1}(e + x) \lesssim_r \sqrt{x}$ for all $x \ge 1$, applying \eqref{eq:ang-int} with $\alpha = 3/2$ gives
\[
h \int_{\T} D^{-2} \log^{r-1}\!\left(e + \frac{D}{h}\right) dm(\xi)
\lesssim h^{1/2} \int_{\T} |1 - z(1 - h)\bar\xi|^{-3/2}\,dm(\xi)
\lesssim \left(\frac{h}{h + d(z)}\right)^{1/2}
\lesssim e^{-(s - T_e(z))_+/2}.
\]
Because $s \ge a$, we have $e^{-(s - T_e(z))_+/2} \le e^{-(a - T_e(z))_+/2} \le 1$. Set
\[
B_a = \int_{\D} e^{-(a - T_e(z))_+/2}\,d\mu(z) > 0.
\]
Using $(1 + |Y_s(z)|)^{r-2} \lesssim 1 + |Y_s(z)|^{r-2}$ and applying H\"older's inequality with exponents $r / (r - 2)$ and $r / 2$ , we obtain
\[
E'(s) \le C_r \left(B_a + B_a^{2/r} E(s)^{1 - 2/r}\right) \qquad (s \ge a).
\]
Dividing by $B_a$ and differentiating $(1 + E(s) / B_a)^{2/r}$ gives
\[
\frac{d}{ds}\left(1 + \frac{E(s)}{B_a}\right)^{2/r}
= \frac{2}{r} \left(1 + \frac{E(s)}{B_a}\right)^{2/r - 1} \frac{E'(s)}{B_a}
\le \frac{4 C_r}{r}.
\]
Integrating from $a$ to $s$ using $E(a) = 0$ gives $$E(s) \le B_a (1 + \frac{4 C_r}{r}(s - a))^{r/2}.$$
  In particular, choosing $a = t \ge 1$ and $s = 2t$ gives
\begin{equation}\label{eq:Lr-diff}
\int_{\D} |Z_{2t}(z) - Z_t(z)|^r\,d\mu(z) \lesssim t^{r/2} B_t \qquad (t \ge 1).
\end{equation}

To recover $Z_\infty$, observe that for any $0 < \varepsilon < R_0$, substituting $u = 2t$ gives
\[
\int_{\varepsilon}^{R_0} \bigl(Z_{2t}(z) - Z_t(z)\bigr)\,\frac{dt}{t}
= \int_{R_0}^{2 R_0} Z_t(z)\,\frac{dt}{t} - \int_{\varepsilon}^{2\varepsilon} Z_t(z)\,\frac{dt}{t}.
\]
Letting $\varepsilon \rightarrow 0$  and $R_0 \to \infty$  gives the exact integral identity
\begin{equation}\label{eq:Zinf-id}
(\log 2) Z_\infty(z) = \int_0^\infty \bigl(Z_{2t}(z) - Z_t(z)\bigr)\,\frac{dt}{t}.
\end{equation}
By \eqref{eq:Zs-deriv}, for $0 < t < 1$ we have $$|Z_{2t}(z) - Z_t(z)| \le \int_t^{2t} |\partial_s Z_s(z)|\,ds \lesssim t,$$ 
 and for $t > \Lambda(z) = T_e(z) + 1$ we have $$|Z_{2t}(z) - Z_t(z)| \lesssim e^{-(t - T_e(z))}.$$ 
  Hence both portions $0 < t < 1$ and $t > \Lambda(z)$ of \eqref{eq:Zinf-id} are bounded in modulus by an absolute constant. On the remaining interval $[1, \Lambda(z)]$, write $Y_t(z) = Z_{2t}(z) - Z_t(z)$ and apply H\"older's inequality with exponents $r / (r - 1)$ and $r$:
\begin{align*}
\int_1^{\Lambda(z)} |Y_t(z)|\,\frac{dt}{t}
&\le \left(\int_1^{\Lambda(z)} t^{\frac{r - p}{2(r - 1)}}\,\frac{dt}{t}\right)^{(r - 1)/r}
     \left(\int_1^{\Lambda(z)} t^{(p - r)/2} |Y_t(z)|^r\,\frac{dt}{t}\right)^{1/r} \\
&\lesssim \Lambda(z)^{(r - p)/(2r)}
     \left(\int_1^{\Lambda(z)} t^{(p - r)/2} |Y_t(z)|^r\,\frac{dt}{t}\right)^{1/r},
\end{align*}
since $r > p$. Raising to the power $p$ and applying Young's inequality with exponents $r / (r - p)$ and $r / p$ gives
\begin{equation}\label{eq:Zinf-pointwise}
|Z_\infty(z)|^p
\lesssim \Lambda(z)^{p/2} + \int_1^{\Lambda(z)} t^{(p - r)/2} |Z_{2t}(z) - Z_t(z)|^r\,\frac{dt}{t}.
\end{equation}
Integrating \eqref{eq:Zinf-pointwise} against $d\mu(z)$ and applying Tonelli's theorem together with \eqref{eq:Lr-diff} gives
\[
\int_{\D} |Z_\infty(z)|^p\,d\mu(z)
\lesssim \int_{\D} \Lambda(z)^{p/2}\,d\mu(z) + \int_1^\infty t^{p/2} B_t\,\frac{dt}{t}.
\]
Finally, by Tonelli's theorem, splitting the $t$-integral at $\Lambda(z)$ gives
\begin{align*}
\int_1^\infty t^{p/2} B_t\,\frac{dt}{t}
&= \int_{\D} \left(\int_1^{\Lambda(z)} t^{p/2 - 1}\,dt + \int_{\Lambda(z)}^\infty t^{p/2 - 1} e^{-(t - \Lambda(z) + 1)/2}\,dt\right) d\mu(z) \\
&\lesssim \int_{\D} \Lambda(z)^{p/2}\,d\mu(z)
\asymp \int_{\D} L(z)^p\,d\mu(z),
\end{align*}
which proves \eqref{eq:R-Lp}.

For the tail assertion, suppose $\int_{\D} L(z)^p\,d\mu(z) < \infty$ and $b$ is supported on $\{w \in \D : d(w) < e^{-N}\}$ with $N \ge 2$. Then $Z_s \equiv 0$ for $0 \le s \le N$, so $Z_{2t} - Z_t \equiv 0$ whenever $2t \le N$. On the set $\{\Lambda < N/2\}$ we have $T_e(z) < N/2 - 1$, so, since $Z_N(z) = 0$,
\[
|Z_\infty(z)| = \left|\int_N^\infty \partial_s Z_s(z)\, ds\right|
\lesssim \int_N^\infty e^{-(s - T_e(z))}\, ds
= e^{T_e(z) - N}
< e^{-N/2 - 1}
< e^{-N/2},
\] and hence
\[
\int_{\{\Lambda < N/2\}} |Z_\infty(z)|^p\,d\mu(z) \lesssim e^{-p N / 2} \mu(\D) \longrightarrow 0 \qquad (N \to \infty).
\]
On the set $\{\Lambda \ge N/2\}$, the integral identity \eqref{eq:Zinf-id} starts at $t = N/2$, so repeating the H\"older and Young step on $[N/2, \Lambda(z)]$  gives
\[
\int_{\{\Lambda \ge N/2\}} |Z_\infty(z)|^p\,d\mu(z)
\lesssim \int_{\{\Lambda \ge N/2\}} \Lambda(z)^{p/2}\,d\mu(z) + \int_{N/2}^{\infty} t^{p/2} B_t\,\frac{dt}{t}.
\]
Because $\int_{\D} \Lambda^{p/2}\,d\mu < \infty$ and $\int_1^\infty t^{p/2} B_t\,\frac{dt}{t} < \infty$, both integrals tend to $0$ as $N \to \infty$, uniformly in $b$.
\end{proof}

We end Section~2 with two lemmas for $\BMOA$.

\begin{lemma}\label{lem:bmoa-overlap}
Let $\sigma$ be a Borel probability measure on $\D$, and for $z \in \D$ write $h_z = 1 - |z|$ and $D(z) = \sigma(R(I_z)) / h_z$. Then for every closed arc $I \subseteq \T$ and every $t > 0$,
\begin{equation}\label{eq:bmoa-level}
\sigma\bigl(R(I) \cap \{z \in \D : D(z) \le t\}\bigr) \le 6 t |I|.
\end{equation}
Hence \begin{equation}\label{eq:bmoa-universal-carleson}
\int_{R(I)} \frac{d\sigma(z)}{\bigl(1 + D(z)\bigr)^2} \le 6 |I|.
\end{equation}
\end{lemma}

\begin{proof}
Fix a closed arc $I \subseteq \T$ and $t > 0$, and let $\rho = \sigma|_{R(I) \cap \{D \le t\}}$. For each $z \in \D$, let $J_z \subseteq \T$ be the closed arc centered at the direction of $z$ of normalized length $h_z / 2$ , and define
\[
b_\rho(\xi) = \int_{\D} \frac{\one_{J_z}(\xi)}{|J_z|}\,d\rho(z), \qquad \xi \in \T.
\]
By Tonelli's theorem,
\[
\int_{\T} b_\rho(\xi)\,d\xi
= \int_{\D} \left(\int_{\T} \frac{\one_{J_z}(\xi)}{|J_z|}\,d\xi\right) d\rho(z)
= \int_{\D} \frac{|J_z|}{|J_z|}\,d\rho(z)
= \rho(\D).
\]
Let $c_I \in \T$ be the center of $I$. For every $z \in R(I) \setminus \{0\}$, we have $h_z \le |I|$ and $\dist_{\T}(z/|z|, c_I) \le |I|/2$. Hence every $\xi \in J_z$ satisfies
\[
\dist_{\T}(\xi, c_I)
\le \dist_{\T}\!\left(\xi, \frac{z}{|z|}\right) + \dist_{\T}\!\left(\frac{z}{|z|}, c_I\right)
\le \frac{h_z}{4} + \frac{|I|}{2}
\le \frac{3}{4}|I|.
\]
 Thus the support of $b_\rho$ lies in the concentric enlargement of $I$ of length at most $\frac{3}{2}|I|$.

Next, suppose $z, w \in \D$ satisfy $h_w \le h_z$ and $|J_w \cap J_z| > 0$. If $z = 0$, then $R(I_0) = \D$ and $w \in R(I_0)$ holds trivially. If $z \neq 0$, then $h_w \le h_z < 1$, so $w \neq 0$. Picking any $\xi \in J_w \cap J_z$, we obtain
\[
\dist_{\T}\!\left(\frac{w}{|w|}, \frac{z}{|z|}\right)
\le \dist_{\T}\!\left(\frac{w}{|w|}, \xi\right) + \dist_{\T}\!\left(\xi, \frac{z}{|z|}\right)
\le \frac{h_w}{4} + \frac{h_z}{4}
= \frac{h_z + h_w}{4}
\le \frac{h_z}{2}.
\]
Together with $h_w \le h_z$, this gives $w \in R(I_z)$. Note also that
  $$|J_z \cap J_w| \le |J_w|\,\one_{\{|J_w \cap J_z| > 0\}}$$
 and $|J_z| \ge h_z / 2$ for all $z \in \D$. Moreover, for every $z \in R(I) \cap \{D \le t\}$, we have
\[
\frac{\rho\bigl(R(I_z)\bigr)}{h_z}
\le \frac{\sigma\bigl(R(I_z)\bigr)}{h_z}
= D(z) \le t.
\]
By symmetry and Fubini's theorem ,
\begin{align*}
\int_{\T} b_\rho(\xi)^2\,d\xi
&= \iint_{\D \times \D} \frac{|J_z \cap J_w|}{|J_z|\,|J_w|}\,d\rho(w)\,d\rho(z) \\
&\le 2 \iint_{\{h_w \le h_z\}} \frac{|J_z \cap J_w|}{|J_z|\,|J_w|}\,d\rho(w)\,d\rho(z) \\
&\le 2 \iint_{\{h_w \le h_z\}} \frac{\one_{\{|J_w \cap J_z| > 0\}}}{|J_z|}\,d\rho(w)\,d\rho(z) \\
&\le 2 \int_{\D} \frac{\rho\bigl(R(I_z)\bigr)}{h_z / 2}\,d\rho(z)
= 4 \int_{\D} \frac{\rho\bigl(R(I_z)\bigr)}{h_z}\,d\rho(z)
\le 4 t \rho(\D).
\end{align*}
Applying the Cauchy--Schwarz inequality on the support of $b_\rho$ gives
\[
\rho(\D)^2
= \left(\int_{\T} b_\rho(\xi)\,d\xi\right)^2
\le \frac{3}{2} |I| \int_{\T} b_\rho(\xi)^2\,d\xi
\le 6 t |I| \rho(\D),
\]
which proves \eqref{eq:bmoa-level}. Finally, using $(1 + D)^{-2} = \int_D^\infty 2(1 + t)^{-3}\,dt$, Fubini's theorem, and \eqref{eq:bmoa-level} gives
\[
\int_{R(I)} \frac{d\sigma(z)}{\bigl(1 + D(z)\bigr)^2}
= \int_0^\infty \frac{2}{(1 + t)^3}\,\sigma\bigl(R(I) \cap \{D \le t\}\bigr)\,dt
\le 6 |I| \int_0^\infty \frac{2 t}{(1 + t)^3}\,dt
= 6 |I|,
\]
proving \eqref{eq:bmoa-universal-carleson}.
\end{proof}

\begin{lemma}\label{lem:bmoa-aux}
Let $0 < p < \infty$.
\begin{enumerate}
\item[(i)] Every bounded subset of $\BMOA$ is a normal family on $\D$.
\item[(ii)] For each $z \in \D$, let $d\omega_z(x)$ be either normalized arc length on $I_z^{\mathrm{nar}}$, with density $16 (1-|z|)^{-1} \one_{I_z^{\mathrm{nar}}}(x)$, or harmonic measure at $z$ with Poisson density $(1 - |z|^2) |e(x) - z|^{-2}$. There exist an absolute constant $c > 0$ and a constant $C_p > 0$ such that for every $f \in \BMOA$ with $\|f\|_{\BMOA} \le 1$,
\begin{equation}\label{eq:bmoa-osc}
\int_{\T} |f^*(x) - f(z)|^p\,d\omega_z(x) \le C_p \qquad (z \in \D),
\end{equation}
and
\begin{equation}\label{eq:bmoa-jn}
\int_{\T} \exp\bigl(c |f^*(x)|\bigr)\,dx \le C_1.
\end{equation}
\item[(iii)] If $\nu$ is a positive Borel measure on $\D$ satisfying $\nu(R(I)) \le |I|$ for every arc $I \subseteq \T$, then there exist absolute constants $c, C > 0$ such that
\begin{equation}\label{eq:bmoa-exp-carleson}
\int_{\D} \exp\bigl(c |f(z)|\bigr)\,d\nu(z) \le C \qquad (\|f\|_{\BMOA} \le 1).
\end{equation}
\item[(iv)] If $u \in \BMO(\T)$ is real-valued with $\|u\|_{\BMO} + \left|\int_{\T} u(x)\,dx\right| \le C$, then there exists $F \in \BMOA$ with $\RePart F = P[u]$ and $\|F\|_{\BMOA} \lesssim C$.
\end{enumerate}
\end{lemma}

\begin{proof}
For (i), by \eqref{eq:bmoa-carleson} we have
\[
\|f\|_{H^2} \le |f(0)| + \|f - f(0)\|_{H^2} \lesssim \|f\|_{\BMOA}.
\]
Writing $f(z) = \sum_{n=0}^{\infty} a_n z^n$, the Cauchy--Schwarz inequality gives, for every $z \in \D$,
\[
|f(z)|
\le \left(\sum_{n=0}^{\infty} |a_n|^2\right)^{1/2} \left(\sum_{n=0}^{\infty} |z|^{2n}\right)^{1/2}
= (1 - |z|^2)^{-1/2} \|f\|_{H^2}.
\]
Thus any bounded subset of $\BMOA$ is uniformly bounded on every compact subset of $\D$, and hence is a normal family on $\D$ by Montel's theorem.

For (ii), by the John--Nirenberg inequality \cite{JN} (see \cite[Chapter VI]{Garnett}), there exist absolute constants $c, C_0 > 0$ such that for every $f \in \BMOA$ with $\|f\|_{\BMOA} \le 1$ and every arc $J \subseteq \T$,
\begin{equation}\label{eq:jn-arc}
\frac{1}{|J|} \int_J \exp\bigl(c |f^*(x) - (f^*)_J|\bigr)\,dx \le C_0.
\end{equation}
Taking $J = \T$ and using $|(f^*)_{\T}| = |f(0)| \le 1$ gives $|f^*(x)| \le |f^*(x) - (f^*)_{\T}| + 1$, and hence
\[
\int_{\T} \exp\bigl(c |f^*(x)|\bigr)\,dx
\le e^c \int_{\T} \exp\bigl(c |f^*(x) - (f^*)_{\T}|\bigr)\,dx
\le e^c C_0 =: C_1,
\]
which proves \eqref{eq:bmoa-jn}.

To prove \eqref{eq:bmoa-osc}, fix $z = r e(y) \in \D$ and set $J_0 = I_z^{\mathrm{nar}}$, so that $|J_0| = (1 - r)/16$. Let $N \ge 1$ be the smallest integer with $2^N |J_0| \ge 1$, and for each $1 \le j \le N$ let $J_j \subseteq \T$ be the concentric arc of length $\min(2^j |J_0|, 1)$ . Notice that $|J_{j-1}| = 2^{j-1}|J_0|$ and $|J_j| \le 2 |J_{j-1}|$ for every $1 \le j \le N$. Using $J_{j-1} \subseteq J_j$ and $\|f^*\|_{\BMO} \le 1$, we have
\begin{align*}
\bigl|(f^*)_{J_j} - (f^*)_{J_{j-1}}\bigr|
&= \left|\frac{1}{|J_{j-1}|} \int_{J_{j-1}} \bigl(f^*(x) - (f^*)_{J_j}\bigr)\,dx\right| \\
&\le \frac{1}{|J_{j-1}|} \int_{J_{j-1}} \bigl|f^*(x) - (f^*)_{J_j}\bigr|\,dx \\
&\le \frac{2}{|J_j|} \int_{J_j} \bigl|f^*(x) - (f^*)_{J_j}\bigr|\,dx
\le 2.
\end{align*}
Summing from $1$ to $j$ yields
\[
\bigl|(f^*)_{J_j} - (f^*)_{J_0}\bigr|
\le \sum_{k=1}^{j} \bigl|(f^*)_{J_k} - (f^*)_{J_{k-1}}\bigr|
\le 2 j \qquad (0 \le j \le N).
\]
Since $u^p \lesssim_p e^{c u}$ for all $u \ge 0$, it follows from \eqref{eq:jn-arc} that
\[
\frac{1}{|J_j|} \int_{J_j} \bigl|f^*(x) - (f^*)_{J_j}\bigr|^p\,dx \lesssim_p 1,
\]
and therefore, by $(a + b)^p \le 2^p (a^p + b^p)$,
\begin{align*}
\frac{1}{|J_j|} \int_{J_j} \bigl|f^*(x) - (f^*)_{J_0}\bigr|^p\,dx
&\le 2^p \left(\frac{1}{|J_j|} \int_{J_j} \bigl|f^*(x) - (f^*)_{J_j}\bigr|^p\,dx + (2 j)^p\right) \\
&\lesssim (1 + j)^p \qquad (0 \le j \le N).
\end{align*}
Next we bound the Poisson kernel $P_z(x) = (1 - r^2) / |e(x) - z|^2$ on each piece of $\T = J_0 \cup \bigcup_{j=1}^{N} (J_j \setminus J_{j-1})$. For $x \in J_0$, we have $|e(x) - z| \ge 1 - r$, so
\[
P_z(x) \le \frac{2(1 - r)}{(1 - r)^2} = \frac{2}{1 - r} = \frac{1}{8 |J_0|}.
\]
For $1 \le j \le N$ and $x \in J_j \setminus J_{j-1}$, we have $$\dist_{\T}(x, y) \ge |J_{j-1}| / 2 = 2^{j-1}(1 - r) / 32.$$
 If $r \ge 1/2$, then $$|e(x) - z| \gtrsim \dist_{\T}(x, y) \gtrsim 2^j (1 - r);$$ 
  if $r < 1/2$, then $|e(x) - z| \ge 1 - r > 1/2$ while $2^j (1 - r) = 32 |J_{j-1}| < 32$, so $|e(x) - z| \gtrsim 2^j (1 - r)$ holds in this case as well. Because $|J_j| \asymp 2^j (1 - r)$ for all $1 \le j \le N$, we obtain
\[
P_z(x)
\le \frac{2(1 - r)}{|e(x) - z|^2}
\lesssim \frac{2^{-2j}}{1 - r}
\asymp \frac{2^{-j}}{|J_j|} \qquad (x \in J_j \setminus J_{j-1}).
\]
Summing over $0 \le j \le N$ gives
\begin{align*}
\int_{\T} \bigl|f^*(x) - (f^*)_{J_0}\bigr|^p P_z(x)\,dx
&\lesssim \sum_{j=0}^{N} 2^{-j} \cdot \frac{1}{|J_j|} \int_{J_j} \bigl|f^*(x) - (f^*)_{J_0}\bigr|^p\,dx \\
&\lesssim \sum_{j=0}^{\infty} 2^{-j} (1 + j)^p
\lesssim 1.
\end{align*}
Setting $p = 1$ in this bound and using $f(z) = \int_{\T} f^*(x) P_z(x)\,dx$ gives
\[
\bigl|f(z) - (f^*)_{J_0}\bigr|
= \left|\int_{\T} \bigl(f^*(x) - (f^*)_{J_0}\bigr) P_z(x)\,dx\right|
\le \int_{\T} \bigl|f^*(x) - (f^*)_{J_0}\bigr| P_z(x)\,dx
\le C_2.
\]
Finally, since $$|f^*(x) - f(z)|^p \le 2^p \bigl(|f^*(x) - (f^*)_{J_0}|^p + C_2^p\bigr),$$ 
  for both $w \in \{P_z,\, |J_0|^{-1}\one_{J_0}\}$ (each satisfying $\int_{\mathbb{T}} w(x)\,dx = 1$), integrating gives
\[
\int_{\mathbb{T}} |f^*(x) - f(z)|^p w(x)\,dx
\le 2^p\!\left(\int_{\mathbb{T}} |f^*(x) - (f^*)_{J_0}|^p w(x)\,dx + C_2^p\right)
\lesssim_p 1,
\]
which proves \eqref{eq:bmoa-osc}.

For (iii), set $a = c / 2$, where $c$ is as in \eqref{eq:bmoa-jn}. Fix $f \in \BMOA$ with $\|f\|_{\BMOA} \le 1$ and $\lambda \in \{1, -1, i, -i\}$. The function $g_\lambda(z) = e^{a \lambda f(z)}$ is holomorphic on $\D$ and satisfies $|g_\lambda(z)|^2 = \exp\bigl(2 a \RePart(\lambda f(z))\bigr)$. Since $$\RePart(\lambda f(z)) = \int_{\T} \RePart(\lambda f^*(x)) P_z(x)\,dx$$
   and $P_z(x)\,dx$ is a probability measure on $\T$, Jensen's inequality gives
\[
|g_\lambda(z)|^2
\le \int_{\T} \exp\bigl(2 a \RePart(\lambda f^*(x))\bigr) P_z(x)\,dx \qquad (z \in \D).
\]
Integrating over $z = r e(y)$ ($0 < r < 1$) and using Tonelli's theorem together with $\int_{\T} P_{r e(y)}(x)\,dy = 1$ and $2 a = c$, we get
\begin{align*}
\int_{\T} |g_\lambda(r e(y))|^2\,dy
&\le \int_{\T} \int_{\T} \exp\bigl(2 a \RePart(\lambda f^*(x))\bigr) P_{r e(y)}(x)\,dx\,dy \\
&= \int_{\T} \exp\bigl(2 a \RePart(\lambda f^*(x))\bigr)\,dx \\
&\le \int_{\T} \exp\bigl(c |f^*(x)|\bigr)\,dx
\le C_1.
\end{align*}
Taking the supremum over $0 < r < 1$ shows that $g_\lambda \in H^2(\D)$ with $\|g_\lambda\|_{H^2}^2 \le C_1$. Because $\nu(R(I)) \le |I|$ for all arcs $I \subseteq \T$, Carleson's $H^2$ embedding theorem (see \cite[Chapter I]{Garnett}) gives an absolute constant $C_3 > 0$ such that
\[
\int_{\D} \exp\bigl(c \RePart(\lambda f(z))\bigr)\,d\nu(z)
= \int_{\D} |g_\lambda(z)|^2\,d\nu(z)
\le C_3 \|g_\lambda\|_{H^2}^2
\le C_1 C_3.
\]
For every complex number $w \in \C$, we have
\[
\max_{\lambda \in \{1, -1, i, -i\}} \RePart(\lambda w)
= \max\bigl(|\RePart w|,\, |\ImPart w|\bigr)
\ge \frac{|w|}{\sqrt{2}},
\]
and hence
\[
\exp\left(\frac{c}{\sqrt{2}} |f(z)|\right)
\le \sum_{\lambda \in \{1, -1, i, -i\}} \exp\bigl(c \RePart(\lambda f(z))\bigr).
\]
Integrating against $d\nu(z)$ yields
\[
\int_{\D} \exp\left(\frac{c}{\sqrt{2}} |f(z)|\right) d\nu(z) \le 4 C_1 C_3,
\]
which proves \eqref{eq:bmoa-exp-carleson} with $c / \sqrt{2}$ in place of $c$ and $C = 4 C_1 C_3$.

For (iv), define the Schwarz integral
\[
F(z) = \int_{\T} \frac{e(x) + z}{e(x) - z}\,u(x)\,dx, \qquad z \in \D.
\]
Since $\RePart\bigl((e(x) + z) / (e(x) - z)\bigr) = P_z(x)$ and $u$ is real-valued, we have $$\RePart F(z) = \int_{\T} P_z(x) u(x)\,dx = P[u](z)$$ and $F(0) = \int_{\T} u(x)\,dx$. On $\T$, the boundary function is $F^* = u + i \widetilde{u}$, where $\widetilde{u}$ is the harmonic conjugate of $u$. Because harmonic conjugation is bounded on $\BMO(\T)$ (see \cite[Chapter VI]{Garnett}), we obtain
\[
\|F\|_{\BMOA}
\le |F(0)| + \|u\|_{\BMO} + \|\widetilde{u}\|_{\BMO}
\lesssim C. \qedhere
\]
\end{proof}

\section{Characterizations of Carleson Measures for the Bloch Space}\label{sec:bloch}

In this section we prove Theorem~\ref{thm:bloch} and Corollary~\ref{cor:bloch-p1}. Throughout this section, for a kernel $K \in \{k, k^\pm\}$ from \eqref{eq:kernel-k} and a narrow box $S = S_t(x)$ with $\mu(S) > 0$, we define the box average and its integrated modulus by
\[
m_K(S) = \frac{1}{\mu(S)} \int_S K_S(w)\,d\mu(w),
\qquad
W_K(z) = \int_{z\in S  } |m_K(S)|\,d\lambda(S),
\qquad z \in \D,
\]
with $m_K(S) = 0$ whenever $\mu(S) = 0$.

\begin{proposition}\label{prop:bloch-upper}
Let $0 < p < \infty$, let $\mu$ be a finite positive Borel measure on $\D$, and let $K \in \{k, k^\pm\}$. Then
\begin{equation}\label{eq:bloch-upper-bound}
\|J_\mu\|_{\B \to L^p(\mu)}^p
\lesssim \int_{\D} L(z)^p\,d\mu(z) + \int_{\D} W_K(z)^p\,d\mu(z).
\end{equation}
Also, whenever the right-hand side of \eqref{eq:bloch-upper-bound} is finite, the inclusion operator $J_\mu : \B \to L^p(\mu)$ is compact.
\end{proposition}

\begin{proof}
Let $f \in \B$ satisfy $\|f\|_{\B} \le 1$. By Lemma~\ref{lem:TK-rep}(i), there exists a complex Borel function $a$ on the box parameter space with $\|a\|_\infty \le C_1$ such that
\[
|f(z) - \mathcal{T}_K a(z)| \le C_1 L(z) \qquad (z \in \D).
\]
Writing $K_S(z) = (K_S(z) - m_K(S)) + m_K(S)$ inside $\mathcal{T}_K a(z)$, we split
\[
\mathcal{T}_K a(z)
= \int_{z\in S } a(S)\bigl(K_S(z) - m_K(S)\bigr)\,d\lambda(S)
+ \int_{z\in S } a(S) m_K(S)\,d\lambda(S)
=: R_a(z) + M_a(z).
\]
Since $\|a\|_\infty \le C_1$, we have
\[
|M_a(z)| \le \int_{z\in S } |a(S)|\,|m_K(S)|\,d\lambda(S) \le C_1 W_K(z) \qquad (z \in \D),
\]
and therefore, by the triangle inequality,
\[
|f(z)| \le C_1 L(z) + C_1 W_K(z) + |R_a(z)| \qquad (z \in \D).
\]

Set $X(S, z) = a(S)(K_S(z) - m_K(S))$ for $z \in S$. Then $X$ is uniformly bounded , and for every box $S$ we have $\int_S X(S, z)\,d\mu(z) = 0$ . By Lemma~\ref{lem:osc-check}, both the real and imaginary parts of $R_a$ satisfy the oscillation condition \eqref{eq:osc-cond} with an absolute constant $B$ independent of $f$ and $\mu$. Applying Lemma~\ref{lem:centered-box} to $\RePart R_a$ and $\ImPart R_a$ , we find absolute constants $C, c > 0$, independent of $f$ and $\mu$, such that
\begin{equation}\label{eq:Ra-tail}
\mu\bigl(\{z \in \D : |R_a(z)| > u\}\bigr)
\le C \int_{\D} \exp\left(-\frac{c u}{L(w)}\right) d\mu(w), \qquad u > 0.
\end{equation}
Applying \eqref{eq:dist-to-Lp} gives
\[
\int_{\D} |R_a(z)|^p\,d\mu(z) \lesssim \int_{\D} L(z)^p\,d\mu(z).
\]
Using $(x + y + z)^p \le 3^p (x^p + y^p + z^p)$ for $x, y, z \ge 0$, we obtain
\begin{align*}
\int_{\D} |f(z)|^p\,d\mu(z)
&\le 3^p C_1^p \int_{\D} L(z)^p\,d\mu(z)
+ 3^p C_1^p \int_{\D} W_K(z)^p\,d\mu(z)
+ 3^p \int_{\D} |R_a(z)|^p\,d\mu(z) \\
&\lesssim_p \int_{\D} L(z)^p\,d\mu(z) + \int_{\D} W_K(z)^p\,d\mu(z).
\end{align*}
Taking the supremum over all $f \in \B$ with $\|f\|_{\B} \le 1$ proves \eqref{eq:bloch-upper-bound}.

Suppose now that the right-hand side of \eqref{eq:bloch-upper-bound} is finite. For $r \in (0, 1)$, let $A_r = \{z \in \D : |z| > r\}$. For any $f \in \B$ with $\|f\|_{\B} \le 1$, we have
\[
\int_{A_r} |f(z)|^p\,d\mu(z)
\le 3^p C_1^p \int_{A_r} L(z)^p\,d\mu(z)
+ 3^p C_1^p \int_{A_r} W_K(z)^p\,d\mu(z)
+ 3^p \int_{A_r} |R_a(z)|^p\,d\mu(z).
\]
The first two integrals do not depend on $f$ and tend to $0$ as $r\rightarrow 1$ by the dominated convergence theorem. For the third integral, the layer-cake formula and \eqref{eq:Ra-tail} give
\begin{align*}
\int_{A_r} |R_a(z)|^p\,d\mu(z)
&= \int_0^\infty p u^{p-1} \mu\bigl(A_r \cap \{|R_a| > u\}\bigr)\,du \\
&\le \int_0^\infty p u^{p-1} \min\left(\mu(A_r),\ C \int_{\D} \exp\left(-\frac{c u}{L(w)}\right) d\mu(w)\right) du.
\end{align*}
The integrand on the right-hand side does not depend on $f$. For each fixed $u > 0$, it tends to $0$ as $r \uparrow 1$ because $\mu$ is finite and hence $\mu(A_r) \to 0$. Moreover, it is bounded above by $C p u^{p-1} \int_{\D} \exp(-c u / L(w))\,d\mu(w)$????????????, whose integral over $(0, \infty)$ equals (by Tonelli's theorem and the substitution $t = c u / L(w)$)
\[
C p c^{-p} \Gamma(p) \int_{\D} L(w)^p\,d\mu(w) < \infty.????????
\]
By the dominated convergence theorem,
\[
\lim_{r \uparrow 1} \sup_{\|f\|_{\B} \le 1} \int_{A_r} |f(z)|^p\,d\mu(z) = 0.
\]

Finally, let $\{f_n\}$ be any bounded sequence in $\B$, say $\|f_n\|_{\B} \le M$. For every $z \in \D$, radial integration gives
\[
|f_n(z)|
\le |f_n(0)| + \int_0^{|z|} \frac{M}{1 - s^2}\,ds
= |f_n(0)| + \frac{M}{2} \log\frac{1 + |z|}{1 - |z|}
\le M + M \log\frac{1}{1 - |z|}.
\]
  Thus $\{f_n\}$ is uniformly bounded on compact subsets of $\D$. By Montel's theorem, there exists a subsequence $\{f_{n_k}\}$ converging uniformly on compact subsets of $\D$ to a holomorphic function $f$. Since $f_{n_k}' \to f'$ uniformly on compact subsets of $\D$, we have $f \in \B$ with $\|f\|_{\B} \le M$, so $\|f_{n_k} - f\|_{\B} \le 2 M$. For any $r \in (0, 1)$,
\[
\int_{\D} |f_{n_k}(z) - f(z)|^p\,d\mu(z)
\le \mu(\D) \sup_{|z| \le r} |f_{n_k}(z) - f(z)|^p
+ (2 M)^p \sup_{\|g\|_{\B} \le 1} \int_{A_r} |g(z)|^p\,d\mu(z).
\]
Given $\varepsilon > 0$, first choose $r \in (0, 1)$ close enough to $1$ so that the second term is less than $\varepsilon / 2$, and then choose $k$ large enough so that the first term is less than $\varepsilon / 2$. Hence $$\lim_{k \to \infty} \int_{\D} |f_{n_k} - f|^p\,d\mu = 0,$$ so $J_\mu : \B \to L^p(\mu)$ is compact.
\end{proof}

\begin{proposition}\label{prop:bloch-lower}
Let $0 < p < \infty$, let $\mu$ be a finite positive Borel measure on $\D$, and let $K \in \{k, k^\pm\}$. Then
\begin{equation}\label{eq:bloch-lower-bound}
\int_{\D} W_K(z)^p\,d\mu(z) \lesssim_p \|J_\mu\|_{\B \to L^p(\mu)}^p.
\end{equation}
\end{proposition}

\begin{proof}
Define the bounded complex Borel function $a_*(S) = \overline{\sgn(m_K(S))}$ on the box parameter space. Then $\|a_*\|_\infty \le 1$, and for every narrow box $S$ we have
\[
a_*(S) m_K(S) = |m_K(S)|.
\]
Writing $K_S(z) = m_K(S) + (K_S(z) - m_K(S))$ in the definition of $\mathcal{T}_K a_*(z)$ gives
\begin{align*}
\mathcal{T}_K a_*(z)
&= \int_{z\in S } a_*(S) m_K(S)\,d\lambda(S)
 + \int_{z\in S } a_*(S)\bigl(K_S(z) - m_K(S)\bigr)\,d\lambda(S) \\
&= W_K(z) + \int_{z\in S } a_*(S)\bigl(K_S(z) - m_K(S)\bigr)\,d\lambda(S).
\end{align*}
Since $W_K(z) \ge 0$ is real, taking real parts gives
\[
\RePart \mathcal{T}_K a_*(z) = W_K(z) + R_*(z),
\]
where
\[
R_*(z) = \RePart \int_{z\in S } a_*(S)\bigl(K_S(z) - m_K(S)\bigr)\,d\lambda(S).
\]

Because $\|a_*\|_\infty \le 1$, Lemma~\ref{lem:TK-rep}(ii) provides a holomorphic function $F_* \in \B$ with $\|F_*\|_{\B} \le C_1$ such that
\[
\bigl|\RePart F_*(z) - \RePart \mathcal{T}_K a_*(z)\bigr| \le C_1 L(z) \qquad (z \in \D).
\]
Writing $W_K(z) = \RePart F_*(z) + (\RePart \mathcal{T}_K a_*(z) - \RePart F_*(z)) - R_*(z)$ and applying the triangle inequality (using $|\RePart F_*(z)| \le |F_*(z)|$), we obtain
\[
W_K(z) \le |F_*(z)| + C_1 L(z) + |R_*(z)| \qquad (z \in \D).
\]
Raising both sides to the power $p$ (using $(A + B + C)^p \le 3^p(A^p + B^p + C^p)$ for $A, B, C \ge 0$) and integrating with respect to $d\mu(z)$ yields
\[
\int_{\D} W_K(z)^p\,d\mu(z)
\lesssim_p \int_{\D} |F_*(z)|^p\,d\mu(z)
+ \int_{\D} L(z)^p\,d\mu(z)
+ \int_{\D} |R_*(z)|^p\,d\mu(z).
\]

For the first integral, since $\|F_*\|_{\B} \le C_1$, we have
\[
\int_{\D} |F_*(z)|^p\,d\mu(z)
\le \|J_\mu\|_{\B \to L^p(\mu)}^p \|F_*\|_{\B}^p
\le C_1^p \|J_\mu\|_{\B \to L^p(\mu)}^p.
\]
For the third integral, set
\[
X(S, z) = \RePart\Bigl[a_*(S)\bigl(K_S(z) - m_K(S)\bigr)\Bigr]
= \RePart\bigl[a_*(S) K_S(z) - |m_K(S)|\bigr],
\]
so that $R_*(z) = \int_{Z\in S } X(S, z)\,d\lambda(S)$. Both $a_*(S)$ and $-|m_K(S)|$ are bounded Borel functions with $L^\infty$-norms bounded by an absolute constant?????????, so Lemma~\ref{lem:osc-check} shows that $X(S, z)$ satisfies \eqref{eq:osc-cond} with an absolute constant $B$. Moreover, for every narrow box $S$ with $\mu(S) > 0$,
\[
\int_S X(S, z)\,d\mu(z)
= \RePart\left[a_*(S) \int_S \bigl(K_S(z) - m_K(S)\bigr)\,d\mu(z)\right]
= 0.
\]
Hence Lemma~\ref{lem:centered-box} applies to $R_*$, and combining its tail estimate with \eqref{eq:dist-to-Lp} gives
\[
\int_{\D} |R_*(z)|^p\,d\mu(z) \lesssim_p \int_{\D} L(z)^p\,d\mu(z).
\]
Finally, by Lemma~\ref{lem:lacunary} (specifically \eqref{eq:radial-lower}), we have $$\int_{\D} L(z)^p\,d\mu(z) \lesssim_p \|J_\mu\|_{\B \to L^p(\mu)}^p.$$ Combining the bounds for all three integrals proves \eqref{eq:bloch-lower-bound}.
\end{proof}

We can now prove our first main theorem.

\begin{proof}[Proof of Theorem~\ref{thm:bloch}]
We first establish the equivalences among (i), (ii), (iii), and (iv). Clearly (ii) implies (i). Choose $K = k^\pm$ in \eqref{eq:kernel-k}. For every narrow box $S = S_t(x)$ with $\mu(S) > 0$, we have
\[
m_{k^\pm}(S)
= \frac{1}{\mu(S)} \int_S k_S^\pm(z)\,d\mu(z)
= \frac{1}{L_t} + i\,\frac{\mu(S_-) - \mu(S_+)}{\mu(S)}.
\]
Since both terms are real, the elementary inequality $(a + b)/\sqrt{2} \le \sqrt{a^2 + b^2} \le a + b$ ($a, b \ge 0$) gives
\[
\frac{1}{\sqrt{2}} \left(\frac{1}{L_t} + \frac{|\mu(S_-) - \mu(S_+)|}{\mu(S)}\right)
\le |m_{k^\pm}(S)|
\le \frac{1}{L_t} + \frac{|\mu(S_-) - \mu(S_+)|}{\mu(S)}.
\]
Integrating against $d\lambda(S) = \frac{8}{\pi \log 2}\,\frac{d\theta\,dh}{h^2}$ (from \eqref{eq:dlambda}) over all narrow boxes   and using \eqref{eq:L-int} to evaluate
 $$\int_{z\in S } L_t^{-1}\,d\lambda(S) = 2(L(z) - 1),$$
 we obtain
\begin{equation}\label{eq:Wkpm-comp}
L(z) + W_{k^\pm}(z)
\asymp L(z) + \frac{8}{\pi} \iint_{S(\theta, h) \ni z} \frac{|\mu(S_-) - \mu(S_+)|}{\mu(S)}\,\frac{d\theta\,dh}{h^2}
\qquad (z \in \D).
\end{equation}
Since $$L(z) = \sqrt{1 + \log_2(1/(1-|z|))} \asymp \sqrt{\log(e/(1-|z|))}$$
 and $\mu$ is finite, combining \eqref{eq:Wkpm-comp} with Propositions~\ref{prop:bloch-upper} and~\ref{prop:bloch-lower} and Lemma~\ref{lem:lacunary} proves the equivalence of (i), (ii), and (iv).

To compare (iii) and (iv), write
\[
H_\mu(z) = \frac{8}{\pi} \iint_{S(\theta, h) \ni z} \frac{|\mu(S_-) - \mu(S_+)|}{\mu(S)}\,\frac{d\theta\,dh}{h^2}.
\]
We compare $V_\mu(z)$ in \eqref{eq:Vmu-def} with $H_\mu(z)$ via the centered-box lemma. Define
 $$a_0(S) = i \sgn(\mu(S_-) - \mu(S_+))$$
 on boxes with $\mu(S) > 0$, and $a_0(S) = 0$ when $\mu(S) = 0$, so that $\|a_0\|_\infty \le 1$. For every $z \in S$ with $\mu(S) > 0$, we have
\begin{align*}
-\RePart\bigl(a_0(S) k_S^\pm(z)\bigr)
&= \sgn\bigl(\mu(S_-) - \mu(S_+)\bigr)\bigl(\one_{S_-}(z) - \one_{S_+}(z)\bigr) \\
&= \sgn\bigl(2\mu(S_z) - \mu(S)\bigr),
\end{align*}
because $2\mu(S_z) - \mu(S) = \mu(S_-) - \mu(S_+)$ when $z \in S_-$ and $2\mu(S_z) - \mu(S) = -(\mu(S_-) - \mu(S_+))$ when $z \in S_+$. On the other hand,
\[
-\RePart\bigl(a_0(S) m_{k^\pm}(S)\bigr) = \frac{|\mu(S_-) - \mu(S_+)|}{\mu(S)}.
\]
(When $\mu(S) = 0$, both sides vanish.) Integrating over all $Z\in S $ with respect to $d\lambda(S) = \frac{1}{\log 2} \cdot \frac{8}{\pi}\,\frac{d\theta\,dh}{h^2}$ gives
\[
\frac{1}{\log 2}\left(\frac{8}{\pi} \iint_{Z\in S } \sgn\bigl(2\mu(S_z) - \mu(S)\bigr)\,\frac{d\theta\,dh}{h^2} - H_\mu(z)\right)
= -\RePart \int_{Z\in S } a_0(S)\bigl(k_S^\pm(z) - m_{k^\pm}(S)\bigr)\,d\lambda(S).
\]
Call the right-hand side $E_0(z)$. Since $H_\mu(z) \ge 0$ and $V_\mu(z)$ is the modulus of the first integral on the left-hand side, the reverse triangle inequality gives
\[
|V_\mu(z) - H_\mu(z)| \le (\log 2)\,|E_0(z)| \qquad (z \in \D).
\]
By Lemmas~\ref{lem:osc-check} and~\ref{lem:centered-box} together with \eqref{eq:dist-to-Lp}, we have
\[
\int_{\D} |E_0(z)|^p\,d\mu(z) \lesssim_p \int_{\D} L(z)^p\,d\mu(z).
\]
Hence
\[
\int_{\D} L(z)^p\,d\mu(z) + \int_{\D} V_\mu(z)^p\,d\mu(z)
\asymp_p \int_{\D} L(z)^p\,d\mu(z) + \int_{\D} H_\mu(z)^p\,d\mu(z),
\]
which proves that (iii) is equivalent to (iv).

We next prove the equivalence of (i) and (v). If $\mu = 0$, both sides vanish, so assume $\mu \ne 0$. By Lemma~\ref{lem:bergman-centered}(i) and $\|\sgn P\mu\|_\infty \le 1$, the Bergman-phase function $F_\mu = P(\sgn P\mu)$ satisfies $\|F_\mu\|_{\B} \le C_0$ with an absolute constant $C_0$ independent of $\mu$. Therefore
\[
\int_{\D} |F_\mu(z)|^p\,d\mu(z) \le C_0^p \|J_\mu\|_{\B \to L^p(\mu)}^p.
\]
Combining this with Lemma~\ref{lem:lacunary} (\eqref{eq:radial-lower}) gives the lower bound
\begin{align*}
\int_{\D} \left(\log\frac{e}{1-|z|} + |F_\mu(z)|^2\right)^{p/2} d\mu(z)
&\asymp_p \int_{\D} L(z)^p\,d\mu(z) + \int_{\D} |F_\mu(z)|^p\,d\mu(z) \\
&\lesssim_p \|J_\mu\|_{\B \to L^p(\mu)}^p.
\end{align*}

For the converse bound, define the nonnegative function
\[
\mathcal{M}_\mu(z) = \int_{\D} |K(z, w)|\,\frac{|P\mu(w)|}{A_\mu(w)}\,dA(w), \qquad z \in \D,
\]
where $K(z, w) = (1 - z\bar w)^{-2}$ and $$A_\mu(w) = \int_{\D} |K(\zeta, w)|\,d\mu(\zeta) > 0.$$ 
 Let $f \in \B$ satisfy $\|f\|_{\B} \le 1$. By Lemma~\ref{lem:bergman-centered}(i), there exists $b \in L^\infty(\D)$ with $\|b\|_\infty \le C_0$ such that $f = P(b)$ on $\D$. Writing
  $$K(z, w) = R(z, w) + |K(z, w)| \overline{P\mu(w)} / A_\mu(w)$$
  gives
\[
f(z) = \int_{\D} b(w) R(z, w)\,dA(w) + \int_{\D} b(w) |K(z, w)|\,\frac{\overline{P\mu(w)}}{A_\mu(w)}\,dA(w).
\]
Since $|b(w)| \le C_0$, the modulus of the second integral is at most $C_0 \mathcal{M}_\mu(z)$???????, so
\begin{equation}\label{eq:f-Mmu-bound}
|f(z)| \le \left|\int_{\D} b(w) R(z, w)\,dA(w)\right| + C_0 \mathcal{M}_\mu(z) \qquad (z \in \D).
\end{equation}
On the other hand, choosing $b_0(w) = \sgn(P\mu(w))$ (which satisfies $\|b_0\|_\infty \le 1$ and $b_0(w) \overline{P\mu(w)} = |P\mu(w)|$) gives the exact identity
\begin{equation}\label{eq:Fmu-Mmu-id}
F_\mu(z) = \int_{\D} b_0(w) R(z, w)\,dA(w) + \mathcal{M}_\mu(z) \qquad (z \in \D).
\end{equation}
Hence
\[
\mathcal{M}_\mu(z) \le |F_\mu(z)| + \left|\int_{\D} b_0(w) R(z, w)\,dA(w)\right|.
\]
Substituting this into \eqref{eq:f-Mmu-bound}, raising to the power $p$, integrating against $d\mu(z)$, and applying Lemma~\ref{lem:bergman-centered}(ii) (\eqref{eq:R-Lp}) to both $b / C_0$ and $b_0$, we obtain
\begin{align*}
\int_{\D} |f(z)|^p\,d\mu(z)
&\lesssim_p \int_{\D} \left|\int_{\D} b(w) R(z, w)\,dA(w)\right|^p d\mu(z) \\
&\qquad + \int_{\D} \left|\int_{\D} b_0(w) R(z, w)\,dA(w)\right|^p d\mu(z)
+ \int_{\D} |F_\mu(z)|^p\,d\mu(z) \\
&\lesssim_p \int_{\D} L(z)^p\,d\mu(z) + \int_{\D} |F_\mu(z)|^p\,d\mu(z) \\
&\asymp_p \int_{\D} \left(\log\frac{e}{1-|z|} + |F_\mu(z)|^2\right)^{p/2} d\mu(z).
\end{align*}
Taking the supremum over all $\|f\|_{\B} \le 1$ proves the equivalence of (i) and (v). Moreover, \[
\|J_{\mu_I}\|_{\B \to L^p(\mu_I)}^p
\asymp_p \int_{R(I)} \left(\log\frac{e}{1-|z|} + |F_{\mu_I}(z)|^2\right)^{p/2} d\mu(z).
\]

Moreover, finiteness of \eqref{eq:bloch-Fmu} yields compactness of $J_\mu : \B \to L^p(\mu)$ directly from Lemma~\ref{lem:bergman-centered}. For each $N \ge 2$, split $f = P(b_f)$ as
\[
f = P\bigl(b_f \one_{\{1-|w| \ge e^{-N}\}}\bigr) + P\bigl(b_f \one_{\{1-|w| < e^{-N}\}}\bigr)
=: T_N f + E_N f.
\]
On the compact set $\{w \in \D : 1 - |w| \ge e^{-N}\}$, the kernel $K(z, w)$ is bounded by $e^{2N}$ uniformly in $z \in \D$, and the unit ball of $\B$ is a normal family on $\D$. Hence any bounded sequence $\{f_n\}$ in $\B$ has a subsequence along which $b_{f_n}$ converges uniformly on $\{1 - |w| \ge e^{-N}\}$, so $T_N f_n$ converges uniformly on $\D$ and therefore in $L^p(\mu)$. Thus $T_N : \B \to L^p(\mu)$ is compact. For the remainder $E_N f$, writing $K = R + |K| \overline{P\mu} / A_\mu$ and using $\|b_f\|_\infty \le C_0$ for $\|f\|_{\B} \le 1$ gives
\[
|E_N f(z)|
\le \left|\int_{\{1-|w| < e^{-N}\}} b_f(w) R(z, w)\,dA(w)\right|
+ C_0 \int_{\{1-|w| < e^{-N}\}} |K(z, w)|\,\frac{|P\mu(w)|}{A_\mu(w)}\,dA(w).
\]
As $N \to \infty$, the $L^p(\mu)$ integral of the first term ???????????tends to $0$ uniformly on the unit ball of $\B$ by the tail assertion of Lemma~\ref{lem:bergman-centered}(ii), while the $L^p(\mu)$ integral of the second term ???????????????tends to $0$ by dominated convergence since $\mathcal{M}_\mu \in L^p(\mu)$. Hence $J_\mu$ is a uniform limit of compact operators and is therefore compact.

Finally, we prove that (ii) and (vi) are equivalent. Applying the quantitative bound just established to the restricted measure $\mu_I = \mu|_{R(I)}$ gives, for every closed arc $I \subseteq \T$,
\[
\|J_{\mu_I}\|_{\B \to L^p(\mu_I)}^p
\asymp_p \int_{R(I)} \left(\log\frac{e}{1-|z|} + |F_{\mu_I}(z)|^2\right)^{p/2} d\mu(z).
\]
If (ii) holds, then as shown in the proof of Proposition~\ref{prop:bloch-upper},
\[
\sup_{\|f\|_{\B} \le 1} \int_{\{|z| > r\}} |f(z)|^p\,d\mu(z) \longrightarrow 0 \qquad (r \rightarrow 1).
\]
Since $R(I) \subseteq \{|z| \ge 1 - |I|\}$, it follows that
\[
\|J_{\mu_I}\|_{\B \to L^p(\mu_I)}^p
\le \sup_{\|f\|_{\B} \le 1} \int_{\{|z| \ge 1 - |I|\}} |f(z)|^p\,d\mu(z)
\longrightarrow 0
\]
uniformly as $|I| \to 0$, proving (vi).

Conversely, suppose (vi) holds. Choose $\ell \in (0, 1/2)$ so small that $\|J_{\mu_I}\|_{\B \to L^p(\mu_I)}^p \le 1$ for every closed arc $I \subseteq \T$ with $|I| = \ell$. Cover $\T$ by finitely many closed arcs $I_1, \dots, I_N$ of length $\ell$; then the outer annulus $\{z \in \D : 1 - |z| \le \ell\}$ is covered by $\bigcup_{j=1}^N R(I_j)$. For every $f \in \B$ with $\|f\|_{\B} \le 1$, radial integration of $|f'|$ gives $|f(z)| \le 1 + \log(1/\ell)$ on $\{|z| < 1 - \ell\}$, and therefore
\begin{align*}
\int_{\D} |f(z)|^p\,d\mu(z)
&\le \int_{\{|z| < 1 - \ell\}} |f(z)|^p\,d\mu(z) + \sum_{j=1}^N \int_{R(I_j)} |f(z)|^p\,d\mu(z) \\
&\le \left(1 + \log\frac{1}{\ell}\right)^p \mu(\D) + N.
\end{align*}
Hence (i) holds, and by the equivalence of (i) and (ii) already proved, (ii) holds as well.
\end{proof}

At $p = 1$, Tonelli's theorem removes the outer integration in both \eqref{eq:bloch-ratio} and \eqref{eq:bloch-Fmu}, connecting $1$-Carleson measures for $\B$ directly to single-box integrals and to the Bergman space $A^1 = L^1(\D, dA) \cap H(\D)$.

\begin{corollary}\label{cor:bloch-p1}
Let $\mu$ be a finite positive Borel measure on $\D$. Boundedness and compactness of $J_\mu : \B \to L^1(\mu)$ are each equivalent to any of the following three conditions:
\begin{equation}\label{eq:bloch-p1-diff}
\int_{\D} \sqrt{\log\frac{1}{1-|z|}}\,d\mu(z)
+ \int_0^1 \int_0^{2\pi} |\mu(S_-) - \mu(S_+)|\,\frac{d\theta\,dh}{h^2} < \infty,
\end{equation}
\begin{equation}\label{eq:bloch-p1-single}
\int_0^1 \int_0^{2\pi} \left|\int_{S(\theta, h)} \left[\left(1 + \frac{h}{\sqrt{\log_2(2/h)}}\right) e^{i\theta} - w\right] d\mu(w)\right| \frac{d\theta\,dh}{h^3} < \infty,
\end{equation}
\begin{equation}\label{eq:bloch-p1-A1}
\int_{\D} \sqrt{\log\frac{e}{1-|z|}}\,d\mu(z) + \|P\mu\|_{A^1} < \infty,
\end{equation}
where $\|P\mu\|_{A^1} = \int_{\D} |P\mu(z)|\,dA(z)$.
\end{corollary}

\begin{proof} 
We show that at $p = 1$ each of \eqref{eq:bloch-p1-diff}, \eqref{eq:bloch-p1-single}, and \eqref{eq:bloch-p1-A1} is equivalent to Theorem~\ref{thm:bloch}.

First, applying Fubini's theorem to the second integral in \eqref{eq:bloch-ratio} at $p = 1$ gives
\begin{align*}
&\int_{\D} \left(\frac{8}{\pi} \iint_{S(\theta, h) \ni z} \frac{|\mu(S_-) - \mu(S_+)|}{\mu(S)}\,\frac{d\theta\,dh}{h^2}\right) d\mu(z)\\
= &\frac{8}{\pi} \int_0^1 \int_0^{2\pi} \frac{|\mu(S_-) - \mu(S_+)|}{\mu(S)} \left(\int_{\D} \one_{S(\theta, h)}(z)\,d\mu(z)\right) \frac{d\theta\,dh}{h^2} \\
= &\frac{8}{\pi} \int_0^1 \int_0^{2\pi} |\mu(S_-) - \mu(S_+)|\,\frac{d\theta\,dh}{h^2},
\end{align*}
because $\int_{\D} \one_{S(\theta, h)}(z)\,d\mu(z) = \mu(S)$ cancels the denominator $\mu(S)$ whenever $\mu(S) > 0$, while both sides vanish when $\mu(S) = 0$. Thus \eqref{eq:bloch-p1-diff} is equivalent to Theorem~\ref{thm:bloch}(iv).

Second, applying Propositions~\ref{prop:bloch-upper} and~\ref{prop:bloch-lower} together with Lemma~\ref{lem:lacunary} to the kernel $K = k$ from \eqref{eq:kernel-k} at $p = 1$ gives
\[
\|J_\mu\|_{\B \to L^1(\mu)} \asymp \int_{\D} L(z)\,d\mu(z) + \int_{\D} W_k(z)\,d\mu(z).
\]
By \eqref{eq:kS-expand}, we have $\RePart k_S(w) \ge L_t^{-1}$ for every $w \in S = S_t(x)$, so 
  $$|m_k(S)| \ge \RePart m_k(S) \ge L_t^{-1}$$
 whenever $\mu(S) > 0$. For every $z \in \operatorname{supp}(\mu)$, the point $z$ lies in the interior of $S$ for $\lambda$-almost every narrow box $  S $????????, and hence $\mu(S) > 0$ for $\lambda$-almost every $z\in S $. Integrating over $z\in S $ and using \eqref{eq:L-int} gives
\[
W_k(z)
= \int_{z\in S } |m_k(S)|\,d\lambda(S)
\ge \int_{z\in S } L_t^{-1}\,d\lambda(S)
= 2\bigl(L(z) - 1\bigr)
\]
for every $z \in \operatorname{supp}(\mu)$, and therefore
\[
\int_{\D} L(z)\,d\mu(z) \le \mu(\D) + \frac{1}{2} \int_{\D} W_k(z)\,d\mu(z).
\]
By Fubini's theorem and $d\lambda(S) = \frac{8}{\pi \log 2}\,\frac{d\theta\,dh}{h^2}$, we get 
\begin{align*}
\int_{\D} W_k(z)\,d\mu(z)
&= \int |m_k(S)|\,\mu(S)\,d\lambda(S)
= \int \left|\int_S k_S(w)\,d\mu(w)\right| d\lambda(S) \\
&= \frac{8}{\pi \log 2} \int_0^1 \int_0^{2\pi} \left|\int_{S(\theta, h)} \left(\frac{1}{\sqrt{1 + \log_2(1/h)}} + \frac{1 - e^{-i\theta} w}{h}\right) d\mu(w)\right| \frac{d\theta\,dh}{h^2}.
\end{align*}
Multiplying the inner integrand by $e^{i\theta} h$ (which has modulus $h$) and using $1 + \log_2(1/h) = \log_2(2/h)$ gives
\[
\left|\int_{S(\theta, h)} \left(\frac{1}{\sqrt{1 + \log_2(1/h)}} + \frac{1 - e^{-i\theta} w}{h}\right) d\mu(w)\right|
= \frac{1}{h} \left|\int_{S(\theta, h)} \left[\left(1 + \frac{h}{\sqrt{\log_2(2/h)}}\right) e^{i\theta} - w\right] d\mu(w)\right|.
\]
Since $\mu(\D) < \infty$, this shows that \eqref{eq:bloch-p1-single} is equivalent to finiteness of $\int_{\D} W_k(z)\,d\mu(z)$ and hence to Theorem~\ref{thm:bloch}.

Third, if $\mu = 0$, then \eqref{eq:bloch-p1-A1} holds trivially, so assume $\mu \ne 0$. Applying Fubini's theorem to $\mathcal{M}_\mu(z)$ from the proof of Theorem~\ref{thm:bloch} gives
\begin{align*}
\int_{\D} \mathcal{M}_\mu(z)\,d\mu(z)
&= \int_{\D} \frac{|P\mu(w)|}{A_\mu(w)} \left(\int_{\D} |K(z, w)|\,d\mu(z)\right) dA(w) \\
&= \int_{\D} |P\mu(w)|\,dA(w)
= \|P\mu\|_{A^1}.
\end{align*}
Since $\mathcal{M}_\mu(z) \ge 0$, the triangle inequality together with \eqref{eq:Fmu-Mmu-id} and Lemma~\ref{lem:bergman-centered}(ii) (\eqref{eq:R-Lp} at $p = 1$) yields
\begin{align*}
\int_{\D} \bigl||F_\mu(z)| - \mathcal{M}_\mu(z)\bigr|\,d\mu(z)
&\le \int_{\D} \left|\int_{\D} \sgn\bigl(P\mu(w)\bigr) R(z, w)\,dA(w)\right| d\mu(z) \\
&\lesssim \int_{\D} L(z)\,d\mu(z).
\end{align*}
Using $L(z) \asymp \sqrt{\log\frac{e}{1 - |z|}}$, it follows that
\[
\int_{\D} \sqrt{\log\frac{e}{1-|z|}}\,d\mu(z) + \int_{\D} |F_\mu(z)|\,d\mu(z)
\asymp \int_{\D} \sqrt{\log\frac{e}{1-|z|}}\,d\mu(z) + \|P\mu\|_{A^1}.
\]
Because $$\sqrt{\log\frac{e}{1-|z|} + |F_\mu(z)|^2} \asymp \sqrt{\log\frac{e}{1-|z|}} + |F_\mu(z)|,$$
 Theorem~\ref{thm:bloch}(v) at $p = 1$ shows that \eqref{eq:bloch-p1-A1} is equivalent to boundedness and compactness of $J_\mu : \B \to L^1(\mu)$.
\end{proof}

\section{Characterizations for Carleson measure for \texorpdfstring{$\BMOA$}{BMOA}}\label{sec:bmoa}

In this section we prove Theorem~\ref{thm:bmoa}.

\begin{proof}[Proof of Theorem~\ref{thm:bmoa}]
If $M = \mu(\D) = 0$, all six statements hold trivially. Assume $M > 0$ and set $\sigma = \mu / M$, so that $\sigma$ is a Borel probability measure on $\D$. Write $h_z = 1 - |z|$ and $D(z) = \sigma(R(I_z)) / h_z$ for $z \in \D$. For every $f \in \BMOA$,
\[
\int_{\D} |f(z)|^p\,d\mu(z) = M \int_{\D} |f(z)|^p\,d\sigma(z),
\]
so taking the supremum over $\|f\|_{\BMOA} \le 1$ gives
\[
\|J_\mu\|_{\BMOA \to L^p(\mu)}^p = M \|J_\sigma\|_{\BMOA \to L^p(\sigma)}^p.
\]
We also record an inequality that will be used several times: for every $x \ge 0$ and every $\alpha \in (0, 1]$,
\[
\log(e + \alpha x) \ge \alpha \log(e + x).
\]
Indeed, setting $\varphi(x) = \log(e + \alpha x) - \alpha \log(e + x)$, we have $\varphi(0) = 1 - \alpha \ge 0$ and
\[
\varphi'(x)
= \frac{\alpha}{e + \alpha x} - \frac{\alpha}{e + x}
= \frac{\alpha(1 - \alpha) x}{(e + \alpha x)(e + x)}
\ge 0
\qquad (x \ge 0),
\]
so $\varphi(x) \ge 0$ for all $x \ge 0$. In particular, for any fixed $M > 0$ and any $x \ge 0$: if $M \ge 1$, then
\[
\log(e + x)
\le \log(e + M x)
\le \log\bigl(M(e + x)\bigr)
= \log M + \log(e + x)
\le (1 + \log M)\log(e + x),
\]
while if $0 < M < 1$, then
\[
M \log(e + x) \le \log(e + M x) \le \log(e + x).
\]
Hence $\log(e + M x) \asymp \log(e + x)$ uniformly for $x \ge 0$. Since $\mu(R(I_z)) / h_z = M D(z)$, it suffices to prove the equivalences  for $\sigma$. Clearly (ii) implies (i).

To prove that (i) implies (iii), define 
\begin{equation}\label{eq:bmoa-test-F}
F(z) = \Log\left(e + \int_{\D} \frac{1 + z\bar w}{1 - z\bar w}\,d\sigma(w)\right), \qquad z \in \D,
\end{equation}
where $\Log$ denotes the principal branch of the logarithm. For every $z, w \in \D$, 
\[
\RePart \frac{1 + z\bar w}{1 - z\bar w}
= \RePart \frac{(1 + z\bar w)(1 - \bar z w)}{|1 - z\bar w|^2}
= \frac{1 - |z\bar w|^2}{|1 - z\bar w|^2}
> 0.
\]
Indeed, 
\begin{align*}
\operatorname{Re}\left( e + \int_{\mathbb{D}} \frac{1 + z\bar{w}}{1 - z\bar{w}}\, d\sigma(w) \right)
&= e + \int_{\mathbb{D}} \frac{1 - |z\bar{w}|^2}{|1 - z\bar{w}|^2}\, d\sigma(w)
> e
\end{align*}
for every $z \in \mathbb{D}$. 
 In particular, $|\ImPart F(z)| < \frac{\pi}{2}$ for all $z \in \D$, and
\[
F(0) = \log\left(e + \int_{\D} 1\,d\sigma(w)\right) = \log(e + 1).
\]
For any $a \in \D$, consider the M\"obius automorphism $\phi_a(z) = (a - z) / (1 - \bar a z)$ and set $g_a = F \circ \phi_a - F(a)$. Then $g_a(0) = 0$, and for every $z \in \D$,
\[
|\ImPart g_a(z)|
\le \bigl|\ImPart F(\phi_a(z))\bigr| + |\ImPart F(a)|
\le \frac{\pi}{2} + \frac{\pi}{2}
= \pi.
\]

Since $f$ is analytic with $f(0)=0$, the function $f^2 = (\operatorname{Re} f)^2 - (\operatorname{Im} f)^2 + 2i(\operatorname{Re} f)(\operatorname{Im} f)$ is also analytic and satisfies $f(0)^2 = 0$. By the mean value property, for every $0 < r < 1$,
\[
\frac{1}{2\pi} \int_{0}^{2\pi} f(re^{i\theta})^2\, d\theta = f(0)^2 = 0.
\]
Taking the real part of both sides yields
\[
\int_{0}^{2\pi} \bigl(\operatorname{Re} f(re^{i\theta})\bigr)^2\, d\theta = \int_{0}^{2\pi} \bigl(\operatorname{Im} f(re^{i\theta})\bigr)^2\, d\theta.
\]
 we obtain
\[
\|g_a\|_{H^2}^2
= \|\RePart g_a\|_{H^2}^2 + \|\ImPart g_a\|_{H^2}^2
= 2 \|\ImPart g_a\|_{H^2}^2
\le 2 \pi^2.
\]
Taking the supremum over $a \in \D$ gives
\[
\|F\|_{\BMOA}
= |F(0)| + \sup_{a \in \D} \|g_a\|_{H^2}
\le \log(e + 1) + \sqrt{2}\pi,
\]
an absolute constant independent of $\sigma$.

Now fix $z \in \D$ and any $w \in R(I_z)$. If $z = 0$, then $R(I_0) = \D$, $h_0 = 1$, and $D(0) = \sigma(\D) = 1$, so
\[
|F(0)| = \RePart F(0) = \log(e + 1) \ge \frac{1}{(2 + \pi)^2} \log\bigl(e + D(0)\bigr).
\]
Assume that $z \ne 0$. Since $w \in R(I_z)$, $w/|w| \in I_z$. Writing $z/|z| = e^{i\theta_z}$ and $w/|w| = e^{i\theta_w}$ with $|\theta_w - \theta_z| \le \pi$, since $I_z$ is centered at $z/|z|$ with normalized arc length $|I_z| = h_z$, we have
\[
\frac{|\theta_w - \theta_z|}{2\pi} \le \frac{|I_z|}{2} = \frac{h_z}{2},
\qquad\text{and hence}\qquad
|\theta_w - \theta_z| \le 2\pi \cdot \frac{h_z}{2} = \pi h_z.
\]
 Noticed $\left|\frac{z}{|z|} - \frac{w}{|w|}\right| \le \pi h_z$. Writing
\[
1 - z\bar w
= (1 - |z|) + |z|(1 - |w|) + |z||w|\left(1 - \frac{z}{|z|}\frac{\bar w}{|w|}\right)
\]
and using $\left|1 - \frac{z}{|z|}\frac{\bar w}{|w|}\right| = \left|\frac{z}{|z|} - \frac{w}{|w|}\right|$, we get
\begin{align*}
|1 - z\bar w|
&\le (1 - |z|) + |z|(1 - |w|) + |z||w|\left|\frac{z}{|z|} - \frac{w}{|w|}\right| \\
&\le h_z + h_z + \pi h_z
= (2 + \pi) h_z.
\end{align*}
At the same time,
\[
1 - |z\bar w|^2 = (1 - |z||w|)(1 + |z||w|) \ge 1 - |z| = h_z.
\]
Therefore, for every $w \in R(I_z)$,
\[
\RePart \frac{1 + z\bar w}{1 - z\bar w}
= \frac{1 - |z\bar w|^2}{|1 - z\bar w|^2}
\ge \frac{h_z}{(2 + \pi)^2 h_z^2}
= \frac{1}{(2 + \pi)^2 h_z}.
\]
Thus ,
\begin{align*}
\RePart \left(e + \int_{\D} \frac{1 + z\bar w}{1 - z\bar w}\,d\sigma(w)\right)
&= e + \int_{\D} \RePart \frac{1 + z\bar w}{1 - z\bar w}\,d\sigma(w) \\
&\ge e + \int_{R(I_z)} \frac{1}{(2 + \pi)^2 h_z}\,d\sigma(w) \\
&= e + \frac{D(z)}{(2 + \pi)^2}.
\end{align*}
Applying  $\log(e + \alpha x) \ge \alpha \log(e + x)$ with $\alpha = (2 + \pi)^{-2}$ and $x = D(z)$ gives
\begin{align*}
|F(z)|
\ge \RePart F(z)
&= \log\left|e + \int_{\D} \frac{1 + z\bar w}{1 - z\bar w}\,d\sigma(w)\right| \\
&\ge \log\left(e + \frac{D(z)}{(2 + \pi)^2}\right)\\
&
\ge \frac{1}{(2 + \pi)^2} \log\bigl(e + D(z)\bigr)
\end{align*}
for all $z \in \D$.We get
\begin{align*}
\int_{\D} \bigl[\log\bigl(e + D(z)\bigr)\bigr]^p d\sigma(z)
&\le (2 + \pi)^{2p} \int_{\D} |F(z)|^p\,d\sigma(z) \\
&\le (2 + \pi)^{2p} \|F\|_{\BMOA}^p \|J_\sigma\|_{\BMOA \to L^p(\sigma)}^p\\
&
\lesssim \|J_\sigma\|_{\BMOA \to L^p(\sigma)}^p.
\end{align*}
This proves (i) $\implies$ (iii).

To prove that (iii) implies (v), define
\[
g(z) = \log 6 + 2 \log\bigl(1 + D(z)\bigr), \qquad z \in \D.
\]
Then $g(z) \ge 0$ for all $z \in \D$, and
\[
e^{-g(z)} = \frac{1}{6\bigl(1 + D(z)\bigr)^2}.
\]
By Lemma~\ref{lem:bmoa-overlap} (\eqref{eq:bmoa-universal-carleson}), for every closed arc $I \subseteq \T$,
\[
\int_{R(I)} e^{-g(z)}\,d\mu(z)
= \frac{M}{6} \int_{R(I)} \frac{d\sigma(z)}{\bigl(1 + D(z)\bigr)^2}
\le \frac{M}{6} \cdot 6 |I|
= M |I|,
\]
which is \eqref{eq:bmoa-carleson-fact}. Also, since $1 \le \log(e + D(z))$ and $1 + D(z) \le e + D(z)$, we have
\[
g(z)
= \log 6 + 2 \log\bigl(1 + D(z)\bigr)
\le (\log 6 + 2) \log\bigl(e + D(z)\bigr),
\]
so condition \eqref{eq:bmoa-box} gives $g \in L^p(\mu)$.

To prove that (v) implies (ii) (and hence (i)), assume there exists $g \ge 0$ in $L^p(\mu)$ satisfying \eqref{eq:bmoa-carleson-fact}, and define the positive measure $d\nu(z) = e^{-g(z)}\,d\sigma(z)$. Dividing \eqref{eq:bmoa-carleson-fact} by $M$ gives $\nu(R(I)) \le |I|$ for every arc $I \subseteq \T$. Hence Lemma~\ref{lem:bmoa-aux}(iii) (\eqref{eq:bmoa-exp-carleson}) yields absolute constants $c, C > 0$ such that
\[
\int_{\D} \exp\bigl(c |f(z)|\bigr)\,d\nu(z) \le C \qquad \bigl(\|f\|_{\BMOA} \le 1\bigr).
\]
Fix any Borel set $E \subseteq \D$ and any $f \in \BMOA$ with $\|f\|_{\BMOA} \le 1$. Split $E$ into
\[
E_1 = \left\{z \in E : |f(z)| \le \frac{4}{c}\bigl(1 + g(z)\bigr)\right\},
\qquad
E_2 = E \setminus E_1.
\]
On $E_1$, we have 
\[
\int_{E_1} |f(z)|^p\,d\sigma(z)
\le \left(\frac{4}{c}\right)^p \int_E \bigl(1 + g(z)\bigr)^p\,d\sigma(z).
\]
On $E_2$, we have $g(z) < 1 + g(z) < \frac{c}{4} |f(z)|$, and therefore $e^{g(z)} \le \exp\bigl(\frac{c}{4} |f(z)|\bigr)$. We find $\sup_{t \ge 0} t^p e^{-c t / 4} < \infty$, so there exists a constant $C_p > 0$ depending only on $p$ such that $t^p e^{c t / 4} \le C_p e^{c t / 2}$ for all $t \ge 0$. Using $d\sigma(z) = e^{g(z)}\,d\nu(z)$ and applying the Cauchy--Schwarz inequality with respect to $d\nu$ on $E_2$, we obtain
\begin{align*}
\int_{E_2} |f(z)|^p\,d\sigma(z)
&= \int_{E_2} |f(z)|^p e^{g(z)}\,d\nu(z) \\
&\le C_p \int_{E_2} \exp\left(\frac{c}{2} |f(z)|\right) d\nu(z) \\
&\le C_p \left(\int_{E_2} 1\,d\nu(z)\right)^{1/2}
\left(\int_{E_2} \exp\bigl(c |f(z)|\bigr)\,d\nu(z)\right)^{1/2} \\
&\le C_p C^{1/2} \nu(E)^{1/2}.
\end{align*}
Combining the bounds on $E_1$ and $E_2$ gives
\[
\int_E |f(z)|^p\,d\sigma(z)
\lesssim \int_E \bigl(1 + g(z)\bigr)^p\,d\sigma(z) + \nu(E)^{1/2}.
\]
To prove compactness in (ii), take $E = \{|z| > r\}$ for $0 < r < 1$. Since $1 + g \in L^p(\sigma)$ and $\nu(\D) \le 1 < \infty$, dominated convergence gives
\[
\sup_{\|f\|_{\BMOA} \le 1} \int_{\{|z| > r\}} |f(z)|^p\,d\sigma(z)
\lesssim \int_{\{|z| > r\}} \bigl(1 + g(z)\bigr)^p\,d\sigma(z) + \nu\bigl(\{|z| > r\}\bigr)^{1/2}
\to 0
\]
    as $r  \rightarrow 1$. Now let $\{f_n\}$ be any bounded sequence in $\BMOA$;  assume $\|f_n\|_{\BMOA} \le 1$ for all $n$. By Lemma~\ref{lem:bmoa-aux}(i), there is a subsequence $\{f_{n_k}\}$ that converges uniformly on compact subsets of $\D$. Then there exits fixed $\varepsilon > 0$, such that
\[
\sup_{\|f\|_{\BMOA} \le 1} \int_{\{|z| > r\}} |f(z)|^p\,d\sigma(z)
\le \frac{\varepsilon}{2^{p+2}}.
\]
Then for all $j, k$,  we have
\begin{align*}
\int_{\D} |f_{n_k} - f_{n_j}|^p\,d\sigma
&= \int_{\{|z| \le r\}} |f_{n_k} - f_{n_j}|^p\,d\sigma
+ \int_{\{|z| > r\}} |f_{n_k} - f_{n_j}|^p\,d\sigma \\
&\le \sup_{|z| \le r} |f_{n_k}(z) - f_{n_j}(z)|^p
+ 2^p \left(\int_{\{|z| > r\}} |f_{n_k}|^p\,d\sigma + \int_{\{|z| > r\}} |f_{n_j}|^p\,d\sigma\right) \\
&\le \sup_{|z| \le r} |f_{n_k}(z) - f_{n_j}(z)|^p + \frac{\varepsilon}{2}.
\end{align*}
By uniform convergence on $\{|z| \le r\}$, the first term is at most $\varepsilon / 2$ for all sufficiently large $j, k$. Thus $\{f_{n_k}\}$ is Cauchy in $L^p(\sigma)$ , proving (ii).

We next prove that (iii) and (iv) are equivalent, both with $R(I_z^I)$ and with $R(I_z) \cap R(I)$. Assume (iii). Fix any closed arc $I \subseteq \T$ and any $z \in R(I)$. By definition, we have
\begin{align*}
|1 - z\bar w|
&\le (1 - |z|) + |z|(1 - |w|) + |z||w|\left|\frac{z}{|z|} - \frac{w}{|w|}\right| \\
&\le h_z + h_z + 2\pi h_z
= (2 + 2\pi) h_z,
\end{align*}
while $1 - |z\bar w|^2 \ge h_z$. Therefore $$\RePart \frac{1 + z\bar w}{1 - z\bar w} \ge (2 + 2\pi)^{-2} h_z^{-1}$$
 for all $w \in R(I_z^I)$. For the test function $F$ in \eqref{eq:bmoa-test-F}, we obtain
\begin{align*}
|F(z)|
\ge \RePart F(z)
&\ge \log\left(e + \frac{\sigma\bigl(R(I_z^I)\bigr)}{(2 + 2\pi)^2 h_z}\right) \\
&\ge \frac{1}{(2 + 2\pi)^2} \log\left(e + \frac{\sigma\bigl(R(I_z^I)\bigr)}{h_z}\right)
\qquad \bigl(z \in R(I)\bigr).
\end{align*}
Since (iii) implies (i) and $F \in \BMOA$, we have $F \in L^p(\sigma)$. Also, $R(I) \subseteq \{z \in \D : |z| \ge 1 - |I|\}$ for every closed arc $I \subseteq \T$. Hence, for every $\delta \in (0, 1)$,
\[
\sup_{|I| \le \delta} \int_{R(I)} \left[\log\left(e + \frac{\sigma\bigl(R(I_z^I)\bigr)}{h_z}\right)\right]^p d\sigma(z)
\le (2 + 2\pi)^{2p} \int_{\{|z| \ge 1 - \delta\}} |F(z)|^p\,d\sigma(z).
\]
As $\delta \rightarrow 0$, the right-hand side tends to $0$ by dominated convergence. Since $\log(e + M x) \asymp\log(e + x)$, this proves \eqref{eq:bmoa-local}. Because $R(I_z) \cap R(I) \subseteq R(I_z^I)$ for every $z \in R(I)$, the version of \eqref{eq:bmoa-local} with $R(I_z) \cap R(I)$ follows immediately as well.

Conversely, assume \eqref{eq:bmoa-local} holds in the weaker form with $R(I_z) \cap R(I)$. Choose $\ell \in (0, 1/4)$ so small that for every closed arc $I \subseteq \T$ of length $\ell$,
\[
\int_{R(I)} \left[\log\left(e + \frac{\mu\bigl(R(I_z) \cap R(I)\bigr)}{1 - |z|}\right)\right]^p d\mu(z) \le 1.
\]
Choose arcs $I_1, \dots, I_N \subseteq \mathbb{T}$ of normalized length $|I_j| = \ell$ ,such that
\[
\mathbb{T} = \bigcup_{j=1}^{N} \frac{1}{2}I_j.
\]
Take any $z \in \D$ with $h_z < \ell / 4$. Then $z / |z|$ lies in the middle half of some $I_j$, so the normalized distance from $z / |z|$ to each endpoint of $I_j$ is at least $\ell / 4$. Since $I_z$ is centered at $z / |z|$ and extends by $h_z / 2 < \ell / 8 < \ell / 4$ on each side, we have $I_z \subseteq I_j$. Together with $h_z < \ell / 4 < \ell = |I_j|$, this forces $R(I_z) \subseteq R(I_j)$, and therefore
\[
R(I_z) \cap R(I_j) = R(I_z^{I_j}) = R(I_z).
\]
It follows that
\begin{align*}
\int_{\{|z| > 1 - \ell / 4\}} \left[\log\left(e + \frac{\mu\bigl(R(I_z)\bigr)}{1 - |z|}\right)\right]^p d\mu(z)
&\le \sum_{j=1}^{N} \int_{R(I_j)} \left[\log\left(e + \frac{\mu\bigl(R(I_z) \cap R(I_j)\bigr)}{1 - |z|}\right)\right]^p d\mu(z) \\
&\le N.
\end{align*}
On the compact disc $\{|z| \le 1 - \ell / 4\}$, we have $1 - |z| \ge \ell / 4$ and $\mu(R(I_z)) \le M$, so
\[
\int_{\{|z| \le 1 - \ell / 4\}} \left[\log\left(e + \frac{\mu\bigl(R(I_z)\bigr)}{1 - |z|}\right)\right]^p d\mu(z)
\le M \left[\log\left(e + \frac{4 M}{\ell}\right)\right]^p
< \infty.
\]
Adding the two integrals gives \eqref{eq:bmoa-box}, so (iii) holds.

Finally, we prove that (i) and (vi) are equivalent for both $b_\mu$ and $\mathcal{P}\mu$. Let $d\omega_z(x)$ be either $\frac{16}{1 - |z|} \one_{I_z^{\mathrm{nar}}}(x)\,dx$ or $\frac{1 - |z|^2}{|e(x) - z|^2}\,dx$, and let $b(x)$ be the corresponding boundary density ($b_\mu(x)$ or $\mathcal{P}\mu(x)$). Since $|I_z^{\mathrm{nar}}| = (1 - |z|) / 16$ and the Poisson kernel integrates to $1$ over $\T$, we have $\int_{\T} d\omega_z(x) = 1$ for every $z \in \D$. By Fubini's theorem, for every nonnegative Borel function $\varphi$ on $\T$,
\[
\int_{\D} \int_{\T} \varphi(x)\,d\omega_z(x)\,d\mu(z)
= \int_{\T} \varphi(x) b(x)\,dx.
\]
Set $\widetilde{b}(x) = b(x) / M$. Then
\[
\int_{\D} \int_{\T} \varphi(x)\,d\omega_z(x)\,d\sigma(z)
= \int_{\T} \varphi(x) \widetilde{b}(x)\,dx,
\]
and taking $\varphi \equiv 1$ gives $$\int_{\T} \widetilde{b}(x)\,dx = \int_{\D} 1\,d\sigma(z) = 1.$$

To show (vi) $\implies$ (i), let $f \in \BMOA$ satisfy $\|f\|_{\BMOA} \le 1$. For every $z \in \D$ and $x \in \T$,
\[
|f(z)|^p \le 2^p \bigl(|f(z) - f^*(x)|^p + |f^*(x)|^p\bigr).
\]
Integrating against $d\omega_z(x)\,d\sigma(z)$ and applying Lemma~\ref{lem:bmoa-aux}(ii) (\eqref{eq:bmoa-osc}) together with the identity above, we obtain
\begin{align*}
\int_{\D} |f(z)|^p\,d\sigma(z)
&= \int_{\D} \int_{\T} |f(z)|^p\,d\omega_z(x)\,d\sigma(z) \\
&\le 2^p \int_{\D} \int_{\T} |f(z) - f^*(x)|^p\,d\omega_z(x)\,d\sigma(z)
+ 2^p \int_{\D} \int_{\T} |f^*(x)|^p\,d\omega_z(x)\,d\sigma(z) \\
&\lesssim 1 + \int_{\T} |f^*(x)|^p \widetilde{b}(x)\,dx.
\end{align*}
Let $c > 0$ be the constant in \eqref{eq:bmoa-jn}, and split $\T$ into
\[
A_1 = \left\{x \in \T : |f^*(x)| \le \frac{2}{c}\log\bigl(e + \widetilde{b}(x)\bigr)\right\},
\qquad
A_2 = \T \setminus A_1.
\]
On $A_1$,
\[
|f^*(x)|^p \widetilde{b}(x)
\le \left(\frac{2}{c}\right)^p \widetilde{b}(x)\bigl[\log\bigl(e + \widetilde{b}(x)\bigr)\bigr]^p.
\]
On $A_2$, we have $\log(e + \widetilde{b}(x)) < \frac{c}{2} |f^*(x)|$, so
\[
\widetilde{b}(x) < e + \widetilde{b}(x) < \exp\left(\frac{c}{2} |f^*(x)|\right).
\]
Since $\sup_{t \ge 0} t^p e^{-c t / 2} < \infty$, there exists a constant $C_p' > 0$ depending only on $p$ such that $t^p e^{c t / 2} \le C_p' e^{c t}$ for all $t \ge 0$, and hence
\[
|f^*(x)|^p \widetilde{b}(x)
\le |f^*(x)|^p \exp\left(\frac{c}{2} |f^*(x)|\right)
\le C_p' \exp\bigl(c |f^*(x)|\bigr)
\qquad (x \in A_2).
\]
Integrating over $A_1$ and $A_2$ and applying \eqref{eq:bmoa-jn} gives
\begin{align*}
\int_{\T} |f^*(x)|^p \widetilde{b}(x)\,dx
&\le \left(\frac{2}{c}\right)^p \int_{\T} \widetilde{b}(x)\bigl[\log\bigl(e + \widetilde{b}(x)\bigr)\bigr]^p dx
+ C_p' \int_{\T} \exp\bigl(c |f^*(x)|\bigr)\,dx \\
&\lesssim 1 + \int_{\T} \widetilde{b}(x)\bigl[\log\bigl(e + \widetilde{b}(x)\bigr)\bigr]^p dx.
\end{align*}
Since $\int_{\T} \widetilde{b}(x)\,dx = 1$ and $\log(e + \widetilde{b}(x)) \ge 1$ everywhere on $\T$, we have
\[
1 = \int_{\T} \widetilde{b}(x)\,dx
\le \int_{\T} \widetilde{b}(x)\bigl[\log\bigl(e + \widetilde{b}(x)\bigr)\bigr]^p dx.
\]
Combining the estimates above gives
\[
\int_{\D} |f(z)|^p\,d\sigma(z)
\lesssim \int_{\T} \widetilde{b}(x)\bigl[\log\bigl(e + \widetilde{b}(x)\bigr)\bigr]^p dx.
\]
Taking the supremum over $\|f\|_{\BMOA} \le 1$ and multiplying by $M$ proves (vi) $\implies$ (i).

Conversely, to prove (i) $\implies$ (vi), let $\Mop$ denote the Hardy--Littlewood maximal operator on $\T$ and define
\[
u(x) = \log \Mop(e + \widetilde{b})(x), \qquad x \in \T.
\]
Since $e + \widetilde{b}(x) \ge e$ for all $x \in \T$, and for every arc $I \subseteq \mathbb{T}$ we have
\[
\frac{1}{|I|} \int_{I} \bigl(e + \widetilde{b}(\zeta)\bigr)\, dm(\zeta)
\ge \frac{1}{|I|} \int_{I} e\, dm(\zeta) = e,
\]
 so $\Mop(e + \widetilde{b})(x) \ge e$ and $u(x) \ge 1$ for all $x \in \T$. By the Lebesgue differentiation theorem, $\Mop(e + \widetilde{b})(x) \ge e + \widetilde{b}(x)$ for almost every $x \in \T$, and therefore
\[
u(x) \ge \log\bigl(e + \widetilde{b}(x)\bigr) \ge 1 \qquad \text{for almost every } x \in \T.
\]
Because $e + \widetilde{b} \in L^1(\T)$ is positive, the Coifman--Rochberg theorem \cite{CR} shows that $u \in \BMO(\T)$ with $\|u\|_{\BMO} \le C_1$ for an absolute constant $C_1$ independent of $\widetilde{b}$.

We next bound $\int_{\T} u(x)\,dx$. Since $u(x) \ge 1$ everywhere on $\T$, we write
\[
u(x) - 1 = \int_0^\infty \one_{\{u(x) > 1 + t\}}\,dt.
\]
Integrating over $\T$ and applying Fubini's theorem gives
\[
\int_{\T} u(x)\,dx
= 1 + \int_{\T} \bigl(u(x) - 1\bigr)\,dx
= 1 + \int_0^\infty \bigl|\{x \in \T : u(x) > 1 + t\}\bigr|\,dt.
\]
The condition $u(x) > 1 + t$ is equivalent to $\Mop(e + \widetilde{b})(x) > e^{1+t}$. Making  $\lambda = e^{1+t}$,  we obtain
\[
\int_{\T} u(x)\,dx
= 1 + \int_e^\infty \bigl|\{x \in \T : \Mop(e + \widetilde{b})(x) > \lambda\}\bigr|\,\frac{d\lambda}{\lambda}.
\]
Because $$\|e + \widetilde{b}\|_{L^1(\T)} = \int_{\T} (e + \widetilde{b}(x))\,dx = e + 1,$$ the weak-$(1, 1)$ inequality for $\Mop$ gives an absolute constant $C_2 > 0$ such that
\[
\bigl|\{x \in \T : \Mop(e + \widetilde{b})(x) > \lambda\}\bigr|
\le \frac{C_2 \|e + \widetilde{b}\|_{L^1(\T)}}{\lambda}
= \frac{C_2 (e + 1)}{\lambda}
\qquad (\lambda > 0).
\]
Yields
\[
1 \le \int_{\T} u(x)\,dx
\le 1 + C_2 (e + 1) \int_e^\infty \frac{d\lambda}{\lambda^2}
= 1 + \frac{C_2 (e + 1)}{e}
=: C_3.
\]
Hence $$\|u\|_{\BMO} + \left|\int_{\T} u(x)\,dx\right| \le C_1 + C_3.$$
  By Lemma~\ref{lem:bmoa-aux}(iv), there exists $G \in \BMOA$ with $\RePart G^* = u$ almost everywhere on $\T$ and $\|G\|_{\BMOA} \le C_4$ for an absolute constant $C_4$ independent of $\widetilde{b}$.

Using $\log(e + \widetilde{b}(x)) \le u(x) = \RePart G^*(x) \le |G^*(x)|$ almost everywhere on $\T$, Fubini's theorem, the pointwise bound $$|G^*(x)|^p \le 2^p (|G^*(x) - G(z)|^p + |G(z)|^p),$$ and Lemma~\ref{lem:bmoa-aux}(ii) (\eqref{eq:bmoa-osc}) applied to $G / C_4$, we obtain
\begin{align*}
\int_{\T} \widetilde{b}(x)\bigl[\log\bigl(e + \widetilde{b}(x)\bigr)\bigr]^p dx
&\le \int_{\T} |G^*(x)|^p \widetilde{b}(x)\,dx \\
&= \int_{\D} \int_{\T} |G^*(x)|^p\,d\omega_z(x)\,d\sigma(z) \\
&\le 2^p \int_{\D} \int_{\T} |G^*(x) - G(z)|^p\,d\omega_z(x)\,d\sigma(z)
+ 2^p \int_{\D} |G(z)|^p\,d\sigma(z) \\
&\lesssim 1 + \|G\|_{\BMOA}^p \|J_\sigma\|_{\BMOA \to L^p(\sigma)}^p \\
&\lesssim 1 + \|J_\sigma\|_{\BMOA \to L^p(\sigma)}^p.
\end{align*}
Multiplying by $M$ proves (i) $\implies$ (vi) and completes the proof of Theorem~\ref{thm:bmoa}.
\end{proof}

\medskip

\noindent\textbf{Data Availability.} Data sharing is not applicable for this article as no datasets were generated or analyzed during the current study.
\medskip

 \noindent\textbf{Funding.}   Not applicable.
 
\medskip

\noindent\textbf{Conflict of interest.} The authors declare no competing interests.

\medskip
 
 \noindent\textbf{Use of Generative-AI tools declaration.} During the preparation of this work, the authors used an artificial-intelligence tool for language editing, LaTeX formatting, and local mathematical reasoning. All mathematical content was written, checked, and approved by the authors, who take full responsibility for the content of the published article.

\end{document}